\documentclass[11pt,reqno]{amsart}

\usepackage[T1]{fontenc}
\usepackage[utf8]{inputenc}
\usepackage{lmodern}
\usepackage{microtype}

\usepackage{amsmath,amssymb,mathtools,mathrsfs}
\usepackage{xcolor}
\usepackage{enumitem}
\usepackage[margin=1.12in]{geometry}
\usepackage[colorlinks=true,linkcolor=blue,citecolor=blue,urlcolor=blue]{hyperref}
\newif\ifshowrevisions
\showrevisionstrue
\ifshowrevisions\definecolor{revisionred}{RGB}{198,0,0}\else\colorlet{revisionred}{black}\fi

\hypersetup{pdftitle={Mixed-curvature rigidity in Hermitian geometry},pdfauthor={Yuqin Guo, Dongmei Zhang, and Fangyang Zheng},pdfsubject={Hermitian geometry},pdfkeywords={mixed curvature, Chern connection, pure type III, Gauduchon connection}}
\newtheorem{theorem}{Theorem}[section]
\newtheorem{conjecture}[theorem]{Conjecture}
\newtheorem{proposition}[theorem]{Proposition}
\newtheorem{lemma}[theorem]{Lemma}
\newtheorem{corollary}[theorem]{Corollary}
\newtheorem{remark}[theorem]{Remark}

\newcommand{\Ric}{\operatorname{Ric}}
\newcommand{\tr}{\operatorname{tr}}
\newcommand{\Vol}{\operatorname{Vol}}
\newcommand{\cC}{\mathcal C}
\newcommand{\cM}{\mathcal M}
\newcommand{\cH}{\mathcal H}
\newcommand{\cP}{\mathcal P}

\title[Mixed-curvature rigidity in Hermitian geometry]
{Mixed-curvature rigidity in Hermitian geometry}

\author{Yuqin Guo}
\address{Yuqin Guo. School of Mathematical Sciences, Chongqing Normal University, Chongqing 401331, China}
\email{1942747285@qq.com; 2024010510007@stu.cqnu.edu.cn}

\author{Dongmei Zhang}
\address{Dongmei Zhang. School of Mathematical Sciences, Chongqing Normal University, Chongqing 401331, China}
\email{{2250825921@qq.com}}

\subjclass[2020]{53C55}
\keywords{mixed curvature, Chern connection, locally conformally K\"ahler manifold, Gauduchon connection, solvmanifold, conformal rigidity, Hermitian Ricci tensor}
\date{}

\begin{document}
\raggedbottom

\begin{abstract}
We classified the conformal changes of invariant metrics on compact quotients. These metrics have pointwise direction-independent first mixed curvature. In pure type III, a sharp estimate rules out direction-independence for all four contractions. This holds even locally inside the conformal class. On compact connected Hermitian manifolds of complex dimension at least two, metrics with pointwise direction-independent $k$-th mixed curvature are unique up to scale in each conformal class. The only exceptions are the exceptional parameters.

Finally, on compact connected locally conformally K\"ahler manifolds with a nonzero minimal-Gauduchon parallel vector field, constant Riemannian mixed curvature with both coefficients nonzero forces the metric to be flat K\"ahler. This includes the exceptional ratio. With no curvature assumption, the Lee form has a zero in complex dimension $n\ge3$. For $n=3$, it is exact.
\end{abstract}

\maketitle

\tableofcontents

\section{Introduction}

For K\"ahler metrics, the curvature tensor has strong symmetries, and a complete K\"ahler manifold of constant holomorphic sectional curvature is locally a complex space form. Its simply connected model is complex projective space, complex Euclidean space, or complex hyperbolic space, according to the sign of the constant. For a general Hermitian metric, the Chern curvature no longer has the K\"ahler symmetries; consequently, its holomorphic sectional curvature does not determine the full tensor. This leads to the constant Chern holomorphic sectional curvature conjecture: if a compact Hermitian metric satisfies $H^c\equiv c$, then it should be K\"ahler for $c\neq0$ and Chern flat for $c=0$. The conjecture is known in complex dimension two by the work of Balas--Gauduchon and Apostolov--Davidov--Mu\v{s}karov \cite{BalasGauduchon1985,ApostolovDavidovMuskarov1996}. In dimension three, Qin--Tian \cite[Theorem~C]{QinTian2026} study the nonzero case. Chen--Li \cite{ChenLi2026} study balanced threefolds in the nonpositive range. Chen--Zheng \cite{ChenZhengThreefold2026} prove the zero case. They do not assume balancedness. The zero case in dimensions four, five, and six is not covered by these results. In every dimension $n\geq7$, however, the examples of Qin--Tian \cite{QinTian2026} disprove the unrestricted zero-curvature implication $H^c\equiv0\Rightarrow R^c\equiv0$; the nonzero branch remains a separate rigidity question.

Mixed curvature brings holomorphic sectional curvature and Ricci curvature into a single geometric framework. It was first introduced by Chu--Lee--Tam \cite{ChuLeeTam2022} in the K\"ahler setting. They also gave a Hermitian version. It uses the first Chern--Ricci tensor. Tang \cite{Tang2026} studied the constant-curvature problem for it. Chen--Tang \cite{ChenTang2026} introduced the four contraction choices. Let $g$ be a Hermitian metric on a complex manifold $M$. Write $R^c$ for its Chern curvature tensor, and let $\Ric^{(k)}$, $1\le k\le4$, denote its four distinct Chern--Ricci contractions. The $k$-th Chern mixed curvature is then defined by
\begin{equation}\label{eq:Chern-mixed-intro}
 \cC^{(k)}_{\alpha,\beta}(X)
 =\alpha\frac{\Ric^{(k)}(X,\overline X)}{|X|^2}
  +\beta H^c(X),\qquad X\in T^{1,0}M\setminus\{0\},
\end{equation}
where $\alpha,\beta\in\mathbb{R}$. Unless otherwise specified, we assume $\beta\neq0$.

For $k=3,4$, pointwise direction-independence is understood for the complex-valued mixed curvature, since the corresponding Chern--Ricci tensors may be non-Hermitian.

Several well-known curvature conditions are special instances of \eqref{eq:Chern-mixed-intro}. The case $\alpha=0$ recovers the classical Chern holomorphic sectional curvature problem; for this topic we refer the reader to the survey \cite{ZhengSurvey2025}. For $X\neq0$, we have
\[
\cC^{(k)}_{1,0}(X)=\frac{\Ric^{(k)}(X,\overline X)}{|X|^2},
\qquad
\cC^{(k)}_{0,1}(X)=H^c(X).
\]
When $g$ is K\"ahler, mixed curvature interpolates further between familiar curvature quantities. $\cC_{1,1}$ coincides with $\Ric^{+}(X,\overline{X})$ introduced by Ni \cite{Ni2021}, while $\cC_{1,-1}$ matches the orthogonal Ricci curvature $\Ric^{\perp}(X,\overline{X})$ from Ni--Zheng \cite{NiZheng2018}. For integers $1\le k\le n$, the quantity $\cC_{k-1,n-k}$ is closely linked to the $k$-Ricci curvature $\Ric_k$ defined by Ni \cite{NiLiouville2021}.

Positivity and nonpositivity of these curvature components carry strong algebraic-geometric consequences for compact K\"ahler manifolds, and a substantial body of work has accumulated along this line.
Yang \cite{Yang2018} proved that compact K\"ahler manifolds satisfying $\cC_{0,1}>0$ are projective and rationally connected, settling a conjecture of Yau \cite{Yau1982}.
Ni \cite{Ni2021} generalized this result, showing the same conclusion holds whenever $\Ric_k>0$ for some $1\le k\le n$.
Matsumura \cite{Matsumura2020,Matsumura2022} established structure theorems for projective manifolds with semipositive holomorphic sectional curvature, i.e., $\cC_{0,1}\ge 0$. For $\alpha>0$ and $\alpha+\beta\ge0$, Chu--Lee--Tam \cite[Theorem~1.2]{ChuLeeTam2022} proved that positive mixed curvature implies projectivity and simple connectivity for compact K\"ahler manifolds.

Zhang--Zhang \cite{ZhangZhang2023} extended Yang's theorem to the quasi-positive setting and verified a conjecture raised by Yang, while Tang \cite[Theorem~1.1(1)]{TangQuasi2024} further proved projectivity for compact K\"ahler manifolds with quasi-positive mixed curvature when $\alpha\ge0$ and $3\alpha+2\beta\ge0$.
Chu--Lee--Zhu \cite{ChuLeeZhu2024} later derived splitting and structural results under the nonnegativity condition $\cC_{\alpha,\beta}\ge 0$. The negative regime of mixed curvature continues the canonical-bundle program originating from negative holomorphic sectional curvature. Wu--Yau \cite{WuYau2016} confirmed a conjecture of Yau: projective K\"ahler manifolds with $\cC_{0,1}<0$ carry ample canonical line bundles. Tosatti--Yang \cite{TosattiYang2017} removed the projectivity assumption from Wu--Yau's statement. Chu--Lee--Tam subsequently treated the general mixed-curvature case, proving ampleness of the canonical bundle for compact K\"ahler manifolds with $\cC_{\alpha,\beta}<0$ under $\alpha\ge0$ and $\beta>0$ \cite[Theorem~1.1(b)]{ChuLeeTam2022}.

Much less is known for non-K\"ahler Hermitian metrics.  Motivated by the constant holomorphic sectional curvature conjecture, Tang proposed the following constant mixed-curvature conjecture.

\begin{conjecture}[Tang's conjecture]\label{conj:Tang}
Let $(M^n,J,g)$ be a compact Hermitian manifold.  Suppose that $\cC^{(1)}_{\alpha,\beta}\equiv c$ with $\beta\neq0$.  If $c\neq0$, then $g$ is K\"ahler.
\end{conjecture}

Tang proved the surface case. In arbitrary dimension, he also proved the Chern K\"ahler-like case under the parameter restriction $(n+2)\alpha+4\beta\neq0$ \cite[Theorem~1.5]{Tang2026}. Chen--Zheng established this result for several classes of Lie--Hermitian manifolds, together with Chern flatness in the zero-constant branch \cite{ChenZheng2025}. Chen--Tang considered all four Chern--Ricci contractions on surfaces \cite{ChenTang2026}. Tang--Wang, by contrast, treated compact locally conformally K\"ahler metrics \cite{TangWang2026}.

For two-step solvable Lie algebras, Guan--Guo recently proved a rigidity theorem \cite[Theorems~1.1 and~1.2]{GuanGuo2026}. Constant Chern holomorphic sectional curvature on a compact two-step Lie--Hermitian solvmanifold with an invariant metric forces $J\mathfrak g'=\mathfrak g'$ and Chern flatness. They also established a Lie-algebraic nonexistence theorem for the mixed Freibert--Swann type under unimodularity alone \cite[Theorems~1.1 and~1.2]{GuanGuo2026}. Their result treats the $\alpha=0$ case of \eqref{eq:Chern-mixed-intro}. Moreover, their algebraic reductions and Chern-curvature nullity identities provide inputs for the mixed-curvature problem considered here \cite[Propositions~3.1 and~4.1, Lemmas~2.2 and~4.2]{GuanGuo2026}. For other canonical connections, Guo--Zhang \cite[Theorems~1--3]{GuoZhangMixed} studied Riemannian and Bismut mixed curvature on unimodular almost-abelian Lie algebras. They also studied Riemannian mixed curvature on unimodular Lie algebras with a $J$-invariant abelian ideal of real codimension two \cite[Theorems~1--3]{GuoZhangMixed}.

Qin and Tian constructed, for every complex dimension $n\ge7$, compact balanced Hermitian metrics with vanishing Chern holomorphic sectional curvature and all four Ricci contractions, but nonzero full Chern curvature \cite{QinTian2026}.

We study mixed-curvature rigidity on two-step solvmanifolds, in conformal classes on compact complex manifolds, and on locally conformally K\"ahler manifolds carrying a minimal-Gauduchon parallel vector field.

Our results concern the following three settings.
\begin{enumerate}[label=\textnormal{(\roman*)},leftmargin=*]
\item Theorem~\ref{thm:all-two-step} studies the first mixed curvature. It works for every unimodular two-step solvable algebra with $\alpha\beta\ne0$. As a special case, it covers the mixed Freibert--Swann type. It does not need $\mathfrak g'+J\mathfrak g'$ to be nilpotent. It also does not need the metric to split. For pure type III, Theorem~\ref{thm:quadratic-gap} gives a positive lower bound. This bound controls the error when we approximate the sectional curvature by a sesquilinear form on the unit sphere.
\item A pure-trace complex-Hessian lemma on compact Hermitian manifolds gives conformal rigidity and classifies direction-independent mixed curvature in the conformal classes of the Qin--Tian examples. We use the conformal formulas of Tang--Wang \cite[Section~2.3]{TangWang2026} and the octonionic curvature identities of Qin--Tian \cite[Theorem~E]{QinTian2026}.
\item Minimal-Gauduchon parallelism yields distinguished curvature identities, a $J$-invariant Ricci obstruction, and a flatness theorem. The first-order equations and universal-cover primitives are due to Moroianu--Perri \cite[Section~7]{MoroianuPerri2026}. Theorems~\ref{thm:lee-zero} and~\ref{thm:lee-period} use the zero set of the Lee form and periods of a Killing flow to give an exactness criterion in higher dimensions.
\end{enumerate}

A Lie algebra $\mathfrak g$ is nonabelian and two-step solvable if
\[
 \mathfrak g'=[\mathfrak g,\mathfrak g]\neq0,
 \qquad [\mathfrak g',\mathfrak g']=0.
\]
For an integrable complex structure $J$, put
\[
 \mathfrak h=\mathfrak g'\cap J\mathfrak g',
 \qquad W=(\mathfrak g'+J\mathfrak g')^\perp.
\]
In the terminology of Freibert--Swann \cite{FreibertSwann2025}, pure type I means $\mathfrak h=0$, pure type II means $J\mathfrak g'=\mathfrak g'$, and pure type III means $W=0$. The last condition is equivalent to $\mathfrak g'+J\mathfrak g'=\mathfrak g$.  For a nonabelian unimodular pure type III algebra, Proposition~\ref{prop:h-nonzero} excludes type I, while type II would force $\mathfrak g'=\mathfrak g$ and is impossible. The mixed type has a simple test. Three objects must all be nonzero at the same time: $\mathfrak h$, $\mathfrak g'/\mathfrak h$, and $W$.

\begin{theorem}\label{thm:pureIII-intro}
Let $(\mathfrak g,J,g)$ be a  unimodular two-step solvable Hermitian Lie algebra satisfying $\mathfrak g'+J\mathfrak g'=\mathfrak g$. Then for every $(\alpha,\beta)\in\mathbb R^2\setminus\{(0,0)\}$, there exists no left-invariant Hermitian metric on $\mathfrak g$ whose first Chern mixed curvature $\mathcal C^{(1)}_{\alpha,\beta}$ is constant.
\end{theorem}

The quotient $A=\mathfrak g'/\mathfrak h$ carries a commutative associative product induced by $[Jx,y]$. In pure type III this product satisfies $A^2=A$. A lift of its identity element yields a curvature operator. This operator has negative compression to $(\mathfrak h^\perp)^{1,0}$ and positive trace on $\mathfrak h^{1,0}$. We then compare two orthonormal bases of a complex two-plane; this eliminates any sesquilinear correction to the sectional curvature.

For invariant metrics, the case $\alpha=0$ is due to Guan--Guo \cite[Theorem~4.3]{GuanGuo2026}. If $\dim_\mathbb R A=1$, the codimension-two result of Chen--Zheng \cite[Theorem~1]{ChenZheng2025} applies, and their Theorem~2 treats the nilpotent-sum case. We record the pure-type consequence here. For $\alpha\beta\neq0$, Section~\ref{sec:all-two-step} handles arbitrary type.

\begin{corollary}\label{cor:pure-complete-intro}
Let $M=\Gamma\backslash G$ be a compact Lie--Hermitian solvmanifold whose Lie algebra is two-step solvable, endowed with an invariant complex structure of pure type. If a left-invariant Hermitian metric on $M$ has constant first Chern mixed curvature and $\beta\neq0$, then this constant vanishes and the metric is Chern-flat. Moreover, under these curvature assumptions, the pure type III case is excluded.
\end{corollary}

Mixed curvature is called \emph{pointwise direction-independent} if its value depends only on the base point.

\begin{theorem}\label{thm:balanced-intro}
Let $(M^n,J,h)$ be a compact connected Hermitian manifold of complex dimension $n\geq 2$, and let $g=e^{2F}h$ be a conformal rescaling of $h$ by a smooth real-valued function $F$. Assume that both Chern mixed curvatures $\cC^{(k)}_{\alpha,\beta}(h)$ and $\cC^{(k)}_{\alpha,\beta}(g)$ are pointwise isotropic, i.e. independent of the chosen tangent direction at each point, and that $\beta\neq 0$. Then $F$ is constant in each of the following cases:
\begin{enumerate}[label=\textnormal{(\roman*)}]
 \item $k=1$ and $n\alpha+\beta\neq 0$;
 \item $k=2$;
 \item $k=3$ or $4$, and $\alpha+\beta\neq 0$.
\end{enumerate}
Moreover, at $n\alpha+\beta=0$ for $k=1$, and at $\alpha+\beta=0$ for $k=3,4$, the pointwise isotropy condition is conformally invariant.
\end{theorem}

The conformal weights in this statement are the formulas of Tang--Wang
\cite[Section~2.3]{TangWang2026}.  Lemma~\ref{lem:balanced-hessian} supplies the global step. In the nonexceptional cases, the conformal equations force
\[
 \sqrt{-1}\partial\bar\partial F=\lambda\omega_h.
\]
Writing $d\omega_h^{n-1}=\ell_h\wedge\omega_h^{n-1}$, Here $\ell_h$ is a real $1$-form. closedness gives $d\lambda=-\lambda\ell_h/(n-1)$.  Thus a nonzero $\lambda$ has a fixed sign, which is incompatible with the complex Hessian at the maximum and minimum of $F$.

For the octonionic manifolds $(X_n,h_n)$ of Qin--Tian, $n\geq7$, the input
\[
 H^c_{h_n}=0,\qquad\Ric_{h_n}^{(k)}=0\ (1\leq k\leq4),\qquad R^c_{h_n}\neq0
\]
is established in \cite[Theorem~E]{QinTian2026}.  We use it to obtain the following conformal description.

\begin{theorem}\label{thm:oct-intro}
Let $(X_n,h_n)$ be a Qin--Tian octonionic manifold with $n\geq 7$, let $g=e^{2F}h_n$ for a smooth real-valued function $F$, and assume $\beta\neq 0$. Then:
\begin{enumerate}[label=\textnormal{(\arabic*)}]
\item For $k=1$ and $n\alpha+\beta\neq 0$, $\cC^{(1)}_{\alpha,\beta}(g)$ is pointwise direction-independent if and only if $F$ is constant; for $n\alpha+\beta=0$, $\cC^{(1)}_{\alpha,\beta}(g)\equiv 0$ for every $F$.
\item For $k=2$, $\cC^{(2)}_{\alpha,\beta}(g)$ is pointwise direction-independent if and only if $F$ is constant.
\item For $k\in\{3,4\}$ and $\alpha+\beta\neq 0$, $\cC^{(k)}_{\alpha,\beta}(g)$ is pointwise direction-independent if and only if $F$ is constant; for $\alpha+\beta=0$, $\cC^{(k)}_{\alpha,\beta}(g)\equiv 0$ for every $F$.
\end{enumerate}
Consequently, every globally constant mixed curvature in this conformal class vanishes identically. No metric in the conformal class $[h_n]$ is K\"ahler, locally conformally K\"ahler, or Chern-flat. Up to scale, $h_n$ is the unique balanced representative and the unique Gauduchon representative.
\end{theorem}

The exceptional metrics form infinite-dimensional families modulo homothety. Balanced Chern-flat products give further examples. These examples have the same conclusions.

For real nonzero tangent vectors, define
\begin{equation}\label{eq:Riem-mixed-intro}
 \cM^g_{\alpha,\beta}(X)
 =\alpha\frac{\Ric^g(X,X)}{|X|^2}+\beta H^g(X),\qquad
 H^g(X)=\frac{g(R^g(X,JX)JX,X)}{|X|^4}.
\end{equation}
We use $R^g(X,Y)=\nabla_X\nabla_Y-\nabla_Y\nabla_X-\nabla_{[X,Y]}$. An LCK metric satisfies $d\omega=\theta\wedge\omega$ with $d\theta=0$. Gauduchon's canonical family has $\nabla^1=\nabla^c$, $\nabla^{-1}=\nabla^b$, and minimal parameter $t=1/3$ \cite{Gauduchon1997}. Moroianu studied Levi--Civita parallel fields \cite{Moroianu2015}. Moroianu--Perri determined the consequences of Gauduchon parallelism. They isolated the minimal parameter as exceptional \cite{MoroianuPerri2026}. At that parameter, their first-order identities imply that the parallel field is orthogonal to the Lee field in every complex dimension. The surface case also has a global exactness theorem. We take these identities as input. We derive the curvature formulas below. We prove Lee exactness in complex dimension three.

\begin{theorem}\label{thm:MG-direction-intro}
Let $(M^{2n},J,g,\theta)$ be a compact connected LCK manifold with $n\geq 2$. Assume that the Gauduchon connection $\nabla^{1/3}$ admits a nonzero parallel vector field $V$, normalized by $|V|=1$. Then
\begin{equation}\label{eq:direction-main-intro}
 H^g(V)=-\frac{7}{36}|\theta|^2,\qquad
 \Ric^g(V,V)=\frac{1}{3}\delta\theta-\frac{1}{18}|\theta|^2.
\end{equation}
Consequently,
\[
 \int_M \Ric^g(V,V)\,d\mu_g
 =-\frac{1}{18}\int_M |\theta|^2\,d\mu_g.
\]
If either $H^g(V)\geq 0$ everywhere or $\Ric^g(V,V)\geq 0$ everywhere, then $g$ is K\"ahler.
\end{theorem}

The following Ricci rigidity theorem applies at every parameter ratio. The directional formula gives a Lee-energy identity with coefficient $2\alpha+7\beta$.

\begin{theorem}\label{thm:MG-Ricci-intro}
Assume the geometric hypotheses of Theorem~\ref{thm:MG-direction-intro}. If the Levi--Civita Ricci tensor is $J$-invariant, then the Lee form vanishes, $g$ is K\"ahler, and $V$ is parallel with respect to the Levi--Civita connection.
\end{theorem}

\begin{theorem}\label{thm:MG-mixed-intro}
Under the geometric hypotheses of Theorem~\ref{thm:MG-direction-intro}, assume $\alpha\beta\neq 0$ and $\cM^g_{\alpha,\beta}\equiv c$. Then $c=0$ and $g$ is flat K\"ahler; moreover, a finite cover of $M$ is a flat complex torus. This conclusion includes the case $2\alpha+7\beta=0$ and requires no sign assumption.
\end{theorem}

Since $H^g(JX)=H^g(X)$, constant mixed curvature with $\alpha\neq0$ forces $\Ric^g$ to be $J$-invariant. We prove Theorem~\ref{thm:MG-Ricci-intro} by comparing two expressions for $S(B,B)-S(A,A)$, where $S=\nabla\theta$, $A=\theta^\sharp$, and $B=JA$. Minimal-Gauduchon parallelism yields $2|\theta|^4/3$. The conformal K\"ahler Ricci formula yields $|\theta|^4/2$. These identities force the Lee form to vanish.

We extend three lines of work. First, we extend Guan--Guo \cite{GuanGuo2026} from \(\alpha=0\) to \(\alpha\beta\ne0\) for first Chern mixed curvature on two-step solvable algebras, and in pure type III to all parameters (Theorems~\ref{thm:all-two-step} and~\ref{thm:pureIII-intro}). Second, using Tang--Wang \cite{TangWang2026}, we prove conformal rigidity on compact Hermitian manifolds and classify the Qin--Tian conformal classes \cite{QinTian2026} (Theorems~\ref{thm:balanced-intro} and~\ref{thm:oct-intro}); this does not solve Tang's conjecture. Third, we extend Moroianu--Perri \cite{MoroianuPerri2026} from first-order identities to curvature rigidity and Lee-form vanishing/exactness (Theorems~\ref{thm:MG-direction-intro}--\ref{thm:lee-period}).

\section{Preliminaries}\label{sec:prelim}

Let $(M^n,h)$ be a Hermitian manifold, and let $\omega_h$ be the fundamental form associated with $h$. Fix a point $p\in M$. Let $\{e_1,\dots,e_n\}$ be a local frame of $(1,0)$ complex tangent vector fields on $M^n$ around $p$, and let $\varphi={}^t(\varphi_1,\dots,\varphi_n)$ be its dual coframe. Write $h=\langle\,,\rangle$. We extend $h$ bilinearly over $\mathbb C$.

Let $\nabla^c$ be the Chern connection. Denote its torsion and curvature by $T^c=T$ and $R^c$, respectively. For any local unitary frame $e$, the components of $R^c$ are
\[
 R^c_{i\bar j k\bar\ell}(h)
 =h\bigl(R^c(e_i,\overline{e_j})e_k,\overline{e_\ell}\bigr).
\]
The four Chern--Ricci contractions are given by
\begin{align*}
 \Ric^{(1)}_{i\bar j}(h)&=h^{k\bar\ell}R^c_{i\bar j k\bar\ell}(h),&
 \Ric^{(2)}_{k\bar\ell}(h)&=h^{i\bar j}R^c_{i\bar j k\bar\ell}(h),\\
 \Ric^{(3)}_{i\bar\ell}(h)&=h^{k\bar j}R^c_{i\bar j k\bar\ell}(h),&
 \Ric^{(4)}_{k\bar j}(h)&=h^{i\bar\ell}R^c_{i\bar j k\bar\ell}(h).
\end{align*}
We need to distinguish the holomorphic sectional curvatures of different metrics. For $X=X^ie_i\neq0$, we write
\[
 H^c_h(X)=
 \frac{R^c_{i\bar j k\bar\ell}(h)X^i\overline{X^j}X^k\overline{X^\ell}}{|X|_h^4}.
\]

We use an elementary polarization fact. It is stated below.
\begin{lemma}\label{lem:Rayleigh}
Let $\mathcal H$ be a complex sesquilinear form on a Hermitian vector space $(E,h)$. Suppose that
\[
 \frac{\mathcal H(X,\overline X)}{|X|_h^2}
\]
is independent of the choice of $X\neq0$. Then $\mathcal H=\lambda h$ for some $\lambda\in\mathbb C$. If $\mathcal H$ is Hermitian, then $\lambda\in\mathbb R$.
\end{lemma}

\begin{proof}
Let $\lambda$ be the common value. Set $\mathcal B=\mathcal H-\lambda h$. Then $\mathcal B(Z,\bar Z)=0$ for all $Z$. Taking $Z=X+Y$ gives
\begin{equation}\label{eq:rayleigh-polarization-1}
0=\mathcal B(X+Y,\overline{X+Y})
=\mathcal B(X,\bar Y)+\mathcal B(Y,\bar X).
\end{equation}
Taking $Z=X+\sqrt{-1}Y$ gives
\begin{equation}\label{eq:rayleigh-polarization-2}
0=\mathcal B(X+\sqrt{-1}Y,\overline{X+\sqrt{-1}Y})
=\mathcal B(X,\bar Y)-\mathcal B(Y,\bar X).
\end{equation}
Adding(\ref{eq:rayleigh-polarization-1}) and(\ref{eq:rayleigh-polarization-2}) yields $2\mathcal B(X,\bar Y)=0$. Subtracting them yields $2\mathcal B(Y,\bar X)=0$. Hence $\mathcal B(X,\bar Y)=0$ for all $X,Y$. Therefore $\mathcal B=0$.

Now assume $\mathcal H$ is Hermitian. Then $\mathcal H(X,\bar X)$ is real, and $h(X,\bar X)$ is real. Since $\mathcal B=0$, we have
\[
\mathcal H(X,\bar X)=\lambda h(X,\bar X).
\]
Because $h(X,\bar X)>0$, it follows that $\lambda\in\mathbb R$.
\end{proof}

We first prove a global lemma. It is needed for Theorem~\ref{thm:balanced-intro}. The lemma holds on any compact Hermitian background.

\begin{lemma}\label{lem:balanced-hessian}
Let $(M^n,J,h)$ be a compact connected Hermitian manifold with $n\geq2$. Let $F$ and $\lambda$ be smooth real-valued functions. Suppose they satisfy
\begin{equation}\label{eq:pure-trace-hessian}
 \sqrt{-1}\partial\bar\partial F=\lambda\omega_h.
\end{equation}
Then $\lambda=0$, and $F$ is constant.
\end{lemma}

\begin{proof}
The map $\eta\mapsto\eta\wedge\omega_h^{n-1}$ is a pointwise isomorphism from real one-forms to real $(2n-1)$-forms. Hence there is a unique real one-form $\ell_h$ such that
\[
d\omega_h^{n-1}=\ell_h\wedge\omega_h^{n-1}.
\]
In the LCK case, $\ell_h=(n-1)\theta$.

The left-hand side of \eqref{eq:pure-trace-hessian} is closed. Applying $d$ and wedging with $\omega_h^{n-2}$ gives
\[
0=d\lambda\wedge\omega_h^{n-1}+\lambda d\omega_h\wedge\omega_h^{n-2}
=\left(d\lambda+\frac{\lambda}{n-1}\ell_h\right)\wedge\omega_h^{n-1}.
\]
By the same isomorphism,
\begin{equation}\label{eq:lambda-transport}
d\lambda=-\frac{\lambda}{n-1}\ell_h.
\end{equation}
Integrating \eqref{eq:lambda-transport} along any smooth path $\gamma$ gives
\[
\lambda(\gamma(t))=\lambda(\gamma(0))
\exp\left(-\frac1{n-1}\int_0^t\ell_h(\dot\gamma(s))\,ds\right).
\]
Since $M$ is connected, $\lambda$ either vanishes identically or has one strict sign everywhere. At a maximum point of $F$, $\lambda\le 0$. At a minimum point, $\lambda\ge 0$. Therefore $\lambda=0$. Taking the trace of \eqref{eq:pure-trace-hessian} yields $\Delta_h F=0$. By the maximum principle, $F$ is constant.
\end{proof}

\begin{remark}
If $h$ is a Gauduchon metric, i.e. $\partial\bar\partial\omega_h^{n-1}=0$, then Stokes' theorem gives
\[
 \int_M\lambda\omega_h^n
 =\int_M\sqrt{-1}\partial\bar\partial F\wedge\omega_h^{n-1}
 =\int_M F\sqrt{-1}\partial\bar\partial\omega_h^{n-1}=0.
\]
Combining this with \eqref{eq:lambda-transport} again forces $\lambda=0$. If $h$ is balanced, then the $1$-form $\ell_h$ vanishes, and \eqref{eq:lambda-transport} reduces to $d\lambda=0$.
\end{remark}

\section{Chern mixed curvature in a conformal class}\label{sec:chern-conformal}
We use the notation and conventions of Section~\ref{sec:prelim}. Let $g=e^{2F}h$. In holomorphic coordinates, the Chern curvature transforms by the standard formula used in \cite[Section~2.3]{TangWang2026}:
\begin{equation}\label{eq:conformal-curvature}
 R^c_{i\bar j k\bar\ell}(g)
 =e^{2F}\bigl(R^c_{i\bar j k\bar\ell}(h)-2F_{i\bar j}h_{k\bar\ell}\bigr),
 \qquad F_{i\bar j}=\partial_i\partial_{\bar j}F.
\end{equation}
Here $F_{i\bar j}=\partial_i\partial_{\bar j}F$. We define
\[
 q_F(X)=\frac{F_{i\bar j}X^i\overline{X^j}}{|X|_h^2},
 \qquad
 \Delta_hF=h^{i\bar j}F_{i\bar j}.
\]

\begin{lemma}[{\cite[Section~2.3]{TangWang2026}}]\label{lem:conformal-formulas}
Let $g=e^{2F}h$. The mixed curvatures then satisfy the following conformal transformation formulas:
\begin{align}
 \cC^{(1)}_{\alpha,\beta}(g)(X)
 &=e^{-2F}\bigl(\cC^{(1)}_{\alpha,\beta}(h)(X)
 -2(n\alpha+\beta)q_F(X)\bigr),\label{eq:conf1}\\
 \cC^{(2)}_{\alpha,\beta}(g)(X)
 &=e^{-2F}\bigl(\cC^{(2)}_{\alpha,\beta}(h)(X)
 -2\alpha\Delta_hF-2\beta q_F(X)\bigr),\label{eq:conf2}\\
 \cC^{(k)}_{\alpha,\beta}(g)(X)
 &=e^{-2F}\bigl(\cC^{(k)}_{\alpha,\beta}(h)(X)
 -2(\alpha+\beta)q_F(X)\bigr),\quad k=3,4.\label{eq:conf34}
\end{align}
\end{lemma}

\begin{proof}[Proof of Theorem~\ref{thm:balanced-intro}]
Pointwise direction-independence gives functions $A_h,A_g\colon M\to\mathbb C$ such that
\[
 \cC_{\alpha,\beta}^{(k)}(h)(X)=A_h,
 \qquad
 \cC_{\alpha,\beta}^{(k)}(g)(X)=A_g,
 \qquad X\ne0.
\]
Set
\[
 \gamma_k=
 \begin{cases}
 n\alpha+\beta,&k=1,\\
 \beta,&k=2,\\
 \alpha+\beta,&k=3,4,
 \end{cases}
 \qquad
 \delta_k=
 \begin{cases}
 1,&k=2,\\
 0,&k\ne2.
 \end{cases}
\]
Lemma~\ref{lem:conformal-formulas} gives
\begin{equation}\label{eq:proof-conformal-A}
 e^{2F}A_g=A_h-2\gamma_kq_F(X)-2\alpha\delta_k\Delta_hF.
\end{equation}
If $\gamma_k\ne0$, then \eqref{eq:proof-conformal-A} gives
\begin{equation}\label{eq:proof-qF-lambda}
 q_F(X)=
 \frac{A_h-e^{2F}A_g-2\alpha\delta_k\Delta_hF}{2\gamma_k},
 \qquad X\ne0.
\end{equation}
By \eqref{eq:proof-qF-lambda},
\[
 F_{i\bar j}X^i\overline{X^j}
 =q_F(X) h_{i\bar j}X^i\overline{X^j}
 \quad\text{for all }X\in T^{1,0}M.
\]
Lemma~\ref{lem:Rayleigh} yields
\[
 F_{i\bar j}=q_F(X) h_{i\bar j}.
\]
Hence
\[
 \sqrt{-1}\,\partial\bar\partial F=q_F(X) \omega_h.
\]
Lemma~\ref{lem:balanced-hessian} then gives $q_F(X)=0$ and $F\equiv\mathrm{constant}$.

Since $\beta\ne0$, we have $\gamma_2=\beta\ne0$. Thus the only exceptional cases are
\[
 k=1,\quad n\alpha+\beta=0,
 \qquad\text{or}\qquad
 k=3,4,\quad \alpha+\beta=0.
\]
In either case,
\[
 \cC_{\alpha,\beta}^{(k)}(e^{2F}h)(X)
 =e^{-2F}\cC_{\alpha,\beta}^{(k)}(h)(X).
\]
This proves the stated conformal invariance and the equivalence of the corresponding zero equations.
\end{proof}

\begin{remark}
Theorem~\ref{thm:balanced-intro} gives uniqueness up to homothety in a compact conformal class away from the exceptional parameter values listed above. On a Riemann surface, every complex Hessian is pure trace. On $\mathbb C^n$ with $\omega_0=\sqrt{-1}\sum_j dz^j\wedge d\bar z^j$, the nonconstant function $F=\sum_j|z^j|^2$ satisfies $\sqrt{-1}\partial\bar\partial F=\omega_0$. These examples illustrate the roles of the dimension and compactness assumptions.
\end{remark}

Qin and Tian constructed compact balanced Hermitian manifolds $(X_n,h_n)$ for every $n\ge 7$. These manifolds satisfy
\begin{equation}\label{eq:oct-input}
 H^c_{h_n}=0,
 \qquad
 \Ric_{h_n}^{(k)}=0\quad(1\leq k\leq4),
 \qquad
 R^c_{h_n}\neq0.
\end{equation}
The $7$-dimensional example arises as a compact quotient of the affine quadric
\[
Q_7=\left\{z\in\mathbb C^8:\sum_{j=1}^8 z_j^2=1\right\}\simeq \operatorname{Spin}_0(7,1)/G_2.
\]
At one base point, its Chern curvature equals the complexification of the octonion associator $4$-form:
\begin{equation}\label{eq:oct-associator}
 R^c(u,\overline v,w,\overline x)=-\Psi_{\mathbb O}(u,\overline v,w,\overline x).
\end{equation}

\begin{proof}[Proof of Theorem~\ref{thm:oct-intro}]
By assumption, the Qin--Tian metric $h_n$ satisfies
\begin{equation}\label{eq:proof-assumptions}
H^c_{h_n}=0,\qquad
\Ric_{h_n}^{(a)}=0\quad (1\leq a\leq4),
\qquad
R^c_{h_n}\neq0.
\end{equation}
For $g=e^{2F}h_n$, formulas \eqref{eq:conf1}--\eqref{eq:conf34} reduce to
\begin{equation}\label{eq:proof-reduced}
\begin{aligned}
\cC_{\alpha,\beta}^{(1)}(g)(X)
 &=-2e^{-2F}(n\alpha+\beta)q_F(X),\\
\cC_{\alpha,\beta}^{(2)}(g)(X)
 &=-2e^{-2F}\bigl(\alpha\Delta_{h_n}F+\beta q_F(X)\bigr),\\
\cC_{\alpha,\beta}^{(a)}(g)(X)
 &=-2e^{-2F}(\alpha+\beta)q_F(X),
 \qquad a=3,4.
\end{aligned}
\end{equation}

In the nonexceptional cases, the coefficient of $q_F(X)$ in the corresponding line of \eqref{eq:proof-reduced} is nonzero. For $k=2$, this coefficient is $\beta\neq0$. Thus direction-independence of the mixed curvature implies that $q_F(X)$ is independent of $X$. Hence $q_F(X)\equiv\lambda$ for a constant $\lambda$. By Lemma~\ref{lem:Rayleigh}, $F_{i\bar j}=\lambda(h_n)_{i\bar j}$. Therefore $\sqrt{-1}\partial\bar\partial F=\lambda\omega_{h_n}$. By Lemma~\ref{lem:balanced-hessian}, $F$ is constant. Then \eqref{eq:proof-reduced} gives all mixed curvatures zero. The converse is immediate.

If $n\alpha+\beta=0$ or $\alpha+\beta=0$, then by \eqref{eq:proof-reduced} the corresponding first, or third and fourth, mixed curvatures vanish identically for every $F$. For $\cC^{(2)}$, there is no exceptional case because $\beta\neq0$. Therefore every globally constant mixed curvature in this conformal class has value zero.

Assume that a metric conformal to $h_n$ is LCK. The LCK property is conformally invariant. Hence $h_n$ is LCK. Write
\[
d\omega_{h_n}=\theta\wedge\omega_{h_n}.
\]
By \eqref{eq:proof-assumptions}, $H^c_{h_n}=0$. Thus $h_n$ is balanced. Hence
\[
0=d\omega_{h_n}^{n-1}
=(n-1)\theta\wedge\omega_{h_n}^{n-1}.
\]
Wedge product with $\omega_{h_n}^{n-1}$ is injective on $1$-forms. Hence $\theta=0$. Therefore $h_n$ is K\"ahler. Then $H^c_{h_n}=0$ implies $R^c_{h_n}=0$, contradicting \eqref{eq:proof-assumptions}. Thus no conformal metric is LCK or K\"ahler.

If $g$ were Chern flat, then
\[
0=R^c_{i\bar j k\bar\ell}(g)
=e^{2F}\bigl(R^c_{i\bar j k\bar\ell}(h_n)-2F_{i\bar j}(h_n)_{k\bar\ell}\bigr).
\]
Therefore
\[
R^c_{i\bar j k\bar\ell}(h_n)
=2F_{i\bar j}(h_n)_{k\bar\ell}.
\]
Taking the first Chern--Ricci trace gives
\[
0=\Ric^{(1)}_{i\bar j}(h_n)=2nF_{i\bar j}.
\]
Thus $F_{i\bar j}=0$. Consequently $R^c_{h_n}=0$, contradicting \eqref{eq:proof-assumptions}.

Finally, if $g$ is balanced, then
\[
\begin{aligned}
0=d\omega_g^{n-1}
&=d\bigl(e^{2(n-1)F}\omega_{h_n}^{n-1}\bigr)\\
&=2(n-1)e^{2(n-1)F}
  dF\wedge\omega_{h_n}^{n-1}.
\end{aligned}
\]
Injectivity of wedge product with $\omega_{h_n}^{n-1}$ gives $dF=0$. Hence $h_n$ is the unique balanced representative up to scale. Since $h_n$ is Gauduchon, Gauduchon's conformal uniqueness theorem \cite{Gauduchon1977} gives the same conclusion for Gauduchon representatives.
\end{proof}

\begin{corollary}\label{cor:exceptional-family}
Assume either $k=1$ with $n\alpha+\beta=0$, or $k\in\{3,4\}$ with $\alpha+\beta=0$. Then the quotient $C^\infty(X_n,\mathbb R)/\mathbb R$ parametrizes an infinite-dimensional family of Hermitian metrics in the conformal class $[h_n]$. Distinct classes give non-homothetic metrics, and every metric in this family has vanishing $k$-th Chern mixed curvature. If the representative function $F$ is nonconstant, then the corresponding metric $e^{2F}h_n$ is neither balanced nor Gauduchon; it is also not locally conformally K\"ahler and not Chern-flat.
\end{corollary}

The construction is stable under balanced Chern-flat products.
\begin{theorem}\label{thm:product-extension}
Let $(Y^m,k)$ be a compact connected balanced Chern-flat Hermitian manifold with $m\ge 1$. Consider the product Hermitian manifold $(Z^{7+m},G)=\bigl(X_7\times Y,\;h_7\oplus k\bigr)$, where $G=h_7\oplus k$ is the direct-sum Hermitian metric. Then $G$ is balanced, its Chern holomorphic sectional curvature vanishes identically, $H_G^c=0$, its four Chern--Ricci contractions vanish, $\Ric_G^{(a)}=0 (1\le a\le 4)$, and its Chern curvature is nonzero, $R_G^c\neq 0$. Moreover, the conclusions of Theorem~\ref{thm:oct-intro} and Corollary~\ref{cor:exceptional-family} remain valid for this product with $n=7+m$.
\end{theorem}

\begin{proof}
Put $n=7+m$. Let $\pi_X$ and $\pi_Y$ be the canonical projections, and omit pullback symbols. The orthogonal holomorphic splitting $T^{1,0}Z=\pi_X^*T^{1,0}X_7\oplus\pi_Y^*T^{1,0}Y$ gives
\begin{equation}\label{eq:product-connection-curvature}
\nabla_G^c=\nabla_{h_7}^c\oplus\nabla_k^c,
\qquad
R_G^c=R_{h_7}^c\oplus R_k^c
     =R_{h_7}^c\oplus0.
\end{equation}
By \eqref{eq:product-connection-curvature}, for $U=(u,v)\neq0$,
\[
|U|_G^4H_G^c(U)
=R_G^c(U,\overline U,U,\overline U)
=R_{h_7}^c(u,\overline u,u,\overline u)=0.
\]
Hence $H_G^c=0$. Again by \eqref{eq:product-connection-curvature},
\[
\Ric_G^{(a)}
=\Ric_{h_7}^{(a)}
 \oplus\Ric_k^{(a)}
=0,\qquad 1\le a\le4.
\]
Moreover,
\[
R_G^c\big|_{T^{1,0}X_7}=R_{h_7}^c\neq0.
\]
Therefore $R_G^c\neq0$.

Write $\omega_X=\omega_{h_7}$ and $\omega_Y=\omega_k$. Since $\omega_X^8=0,\qquad \omega_Y^{m+1}=0$, we have
\[
\omega_G^{n-1}
=\binom{m+6}{6}\omega_X^6\wedge\omega_Y^m
+\binom{m+6}{7}\omega_X^7\wedge\omega_Y^{m-1}.
\]
Because $h_7$ and $k$ are balanced,
\[
d\omega_X^6=0,\qquad d\omega_Y^{m-1}=0,
\qquad d\omega_X^7=0,\qquad d\omega_Y^m=0.
\]
Hence
\[
\begin{aligned}
d\omega_G^{n-1}
={}&\binom{m+6}{6}
 \bigl(d\omega_X^6\wedge\omega_Y^m
       +\omega_X^6\wedge d\omega_Y^m\bigr)\\
&+\binom{m+6}{7}
 \bigl(d\omega_X^7\wedge\omega_Y^{m-1}
       +\omega_X^7\wedge d\omega_Y^{m-1}\bigr)
=0.
\end{aligned}
\]
Thus $G$ is balanced. We have proved
\[
H_G^c=0,\qquad
\Ric_G^{(a)}=0\quad(1\le a\le4),
\qquad R_G^c\neq0.
\]
Therefore the proofs of Theorem~\ref{thm:oct-intro} and Corollary~\ref{cor:exceptional-family} apply to $(Z,G)$ with $n=7+m$.
\end{proof}

There are many non-torus examples for $Y$. For example, one may take compact quotients of unimodular complex Lie groups. Such manifolds admit a holomorphic parallelization. Their standard invariant Hermitian metric is Chern-flat. Moreover, unimodularity ensures that this metric is balanced \cite{Boothby1958}.

\section{Pure-type solvmanifold rigidity}\label{sec:pure}\label{sec:pure-algebra}
We now turn to Theorem~\ref{thm:pureIII-intro}. Until the proof of Corollary~\ref{cor:pure-complete-intro}, we assume that $\mathfrak g$ is nonabelian, unimodular, and two-step solvable, that $J$ is integrable, and that $\mathfrak g'+J\mathfrak g'=\mathfrak g$.

Set $\mathfrak h=\mathfrak g'\cap J\mathfrak g'$. We use the algebraic reductions and curvature-nullity statements of Guan--Guo \cite[Proposition~4.1 and Lemma~4.2]{GuanGuo2026}. We record these results in our notation and refer to their proofs.

\begin{lemma}[{\cite[Proposition~4.1]{GuanGuo2026}}]\label{lem:h-ideal}
The subspace $\mathfrak h$ forms a $J$-invariant abelian ideal inside $\mathfrak g$.
\end{lemma}

Choose a subspace $V\subset\mathfrak g'$ complementary to $\mathfrak h$. In the quotient $\overline{\mathfrak g}=\mathfrak g/\mathfrak h$, we identify $V$ with its image and have $\overline{\mathfrak g}=V\oplus JV, \overline{\mathfrak g}'=V, V\cap JV=0$.

\begin{lemma}[{\cite[Proposition~4.1]{GuanGuo2026}}]\label{lem:assoc-algebra}
The induced complex structure on $\overline{\mathfrak{g}}$ is abelian. On $V$, the bracket-induced multiplication
\begin{equation}\label{eq:circle-product}
 x\circ y=[Jx,y],\qquad x,y\in V,
\end{equation}
defines a finite-dimensional commutative associative algebra $A=(V,\circ)$ satisfying the idempotence condition $A^2=A\neq0$. In addition, neither $\overline{\mathfrak g}$ nor $\mathfrak g$ is nilpotent.
\end{lemma}

The assertions concerning the quotient and the algebra are due to \cite[Proposition~4.1]{GuanGuo2026}. In that reference, the product in \cite[(21)--(22)]{GuanGuo2026} is normalized by $[Jx,y]\equiv 2(x\circ y)\pmod{\mathfrak h}$; our \eqref{eq:circle-product} is twice that product. Commutativity, associativity, and the idempotence condition $A^2=A$ are unaffected by this normalization. The final assertion follows from $[\overline{\mathfrak g},V]=[JV,V]=V\neq0, \gamma_k(\overline{\mathfrak g})=V\quad(k\ge2)$.

\begin{lemma}\label{lem:unit}
Every nonzero finite-dimensional commutative associative algebra $A$ over $\mathbb R$ or $\mathbb C$ satisfying $A^2=A$ admits an identity element.
\end{lemma}
\begin{proof}
Adjoin a formal unit to $A$, and form the commutative algebra $B=\mathbb K\oplus A$ over the ground field $\mathbb K$. Choose a basis $a_1,\dots,a_m$ of $A$. Since $A^2=A$, each $a_i$ is a sum of products of elements of $A$. Expanding the second factor in the chosen basis gives $a_i=\sum_{j=1}^m b_{ij}a_j,\qquad b_{ij}\in A$. Set $T=(b_{ij})$. Then
\[
(I-T)(a_1,\dots,a_m)^t=0.
\]
The adjugate identity over the commutative ring $B$ yields
\begin{equation}\label{eq:det-annihilates}
\det(I-T)\,a_i=0\qquad(1\le i\le m).
\end{equation}
Modulo the ideal $A$, the determinant satisfies $\det(I-T)=1$. Hence
\[
\det(I-T)=1-e
\]
for some $e\in A$. By \eqref{eq:det-annihilates},
\[
(1-e)A=0.
\]
Therefore $ea=a$ for all $a\in A$. Since $A$ is commutative, $e$ is a two-sided identity element. In particular, $e^2=e$.
\end{proof}

\begin{proposition}[{\cite[Lemma~4.2]{GuanGuo2026}}]\label{prop:h-nonzero}
When $\mathfrak g$ is unimodular, we have $\mathfrak h=\mathfrak g'\cap J\mathfrak g'\neq 0$.
\end{proposition}

\begin{remark}\label{rem:pureIII-example}
For every integer $m=\dim_{\mathbb R}(\mathfrak g'/\mathfrak h)\ge 1$, the pure type III class is nonempty. Take $A=\mathbb R^m$ with coordinatewise multiplication and unit, and set $E=A\otimes_{\mathbb R}\mathbb C$. Consider the realification $\mathfrak g=E_{\mathbb R}\oplus A\oplus JA$. Let $J$ act on $E$ as multiplication by $\sqrt{-1}$, and endow $A\oplus JA$ with its standard complex structure. For $x,y\in A$ and $u\in E$, define the brackets by $[Jx,y]=xy,\qquad [Jx,u]=-\frac12 L_x^{\mathbb C}u$.

All other basic brackets vanish, up to skew-symmetry. Since the operators $L_x$ commute, these brackets define a semidirect product. The action on $E$ is $\mathbb C$-linear, and $xy=yx$ on $A$; hence $J$ is integrable. Moreover,
\[
\mathfrak g'=A\oplus E_{\mathbb R},\qquad
\mathfrak g'\cap J\mathfrak g'=E_{\mathbb R},\qquad
\mathfrak g'+J\mathfrak g'=\mathfrak g.
\]
For $x\in A$, the operator $\operatorname{ad}_{Jx}$ has trace $\operatorname{tr}L_x$ on $A$. Its real trace on $E_{\mathbb R}$ equals
\[
2\operatorname{Re}\operatorname{tr}\Bigl(-\frac12 L_x^{\mathbb C}\Bigr)
=-\operatorname{tr}L_x.
\]
For $z\in\mathfrak g'$, the operator $\operatorname{ad}_z$ squares to zero and hence has trace zero. Therefore $\mathfrak g$ is unimodular. This is a Lie-algebra-level construction and requires no lattice.
\end{remark}

Let $r=\dim_{\mathbb{C}}\mathfrak{h}^{1,0}>0$. Set $V=\mathfrak{g}'\cap\mathfrak{h}^{\perp}$. The summands $\mathfrak h$ and $V\oplus JV$ are orthogonal. Choose a unitary basis $e_1,\dots,e_r$ for $\mathfrak{h}^{1,0}$, and a real basis $x_{r+1},\dots,x_n$ for $V$. Define
\[
e_{\alpha}=\frac{1}{\sqrt{2}}\big(x_{\alpha}-\sqrt{-1}\,Jx_{\alpha}\big),\qquad r+1\le\alpha\le n.
\]
This invariant $(1,0)$-frame is orthogonal across the two blocks. The second block need not be unitary. The $(0,1)$ part of the Chern connection on $T^{1,0}$ is the Dolbeault operator, so for invariant $(1,0)$-fields $X,Y$ we have
\begin{equation}\label{eq:Chern-01}
 \nabla^c_{\overline X}Y=[\overline X,Y]^{1,0}.
\end{equation}
Conjugation gives the corresponding identity on $T^{0,1}$. Metric compatibility fixes all remaining connection components.

\begin{lemma}[{\cite[Lemma~4.2 and (9)]{GuanGuo2026}}]\label{lem:connection-h}
For $1\leq i\leq r$, the Chern covariant derivatives in the $e_i$ and $\overline{e_i}$ directions vanish on all invariant complex vector fields:
\begin{equation}\label{eq:connection-h-zero}
 \nabla^c_{e_i}e_p=\nabla^c_{\overline{e_i}}e_p=0,
 \qquad 1\leq p\leq n,
\end{equation}
and likewise for their conjugates.
\end{lemma}

\begin{proposition}[{\cite[Lemma~4.2]{GuanGuo2026}}]\label{prop:curvature-null-h}
For every $1\leq i\leq r$ and $1\leq p\leq n$,
\[
 R^c(e_i,\overline{e_p})=R^c(e_p,\overline{e_i})=0.
\]
Consequently,
\[
 H^c(e_i)=0,
 \qquad
 \Ric^{(1)}(e_i,\overline{e_i})=0.
\]
\end{proposition}

\begin{proposition}\label{prop:pureIII-constant}
Under the hypotheses of Theorem~\ref{thm:pureIII-intro}, if $\cC^{(1)}_{\alpha,\beta}$ is constant, then this constant is zero. The assertion remains valid when $\beta=0$.
\end{proposition}

\begin{proof}
By Proposition~\ref{prop:h-nonzero}, there exists a unit vector $U\in\mathfrak h^{1,0}$. By Proposition~\ref{prop:curvature-null-h},
\[
H^c(U)=0,\qquad \Ric^{(1)}(U,\overline U)=0.
\]
Hence
\[
\cC^{(1)}_{\alpha,\beta}(U)
=\alpha\Ric^{(1)}(U,\overline U)+\beta H^c(U)=0.
\]
Since $\cC^{(1)}_{\alpha,\beta}$ is constant, its constant value equals its value at $U$. Therefore the constant is zero. This argument does not use $\beta\neq0$, so it also applies when $\beta=0$.
\end{proof}

We now exclude the case of the zero equation. Set $m=\dim_{\mathbb R}(\mathfrak g'/\mathfrak h), \mathcal E=\mathfrak h^{1,0}, \mathcal Q=(\mathfrak h^\perp)^{1,0}$.,Here $m>0$. Indeed, if $\mathfrak g'=\mathfrak h$, then pure type III would imply $\mathfrak g=\mathfrak g'$, contradicting nonabelian two-step solvability. Moreover,
$\dim_{\mathbb C}\mathcal Q=m, \dim_{\mathbb C}\mathcal E=r>0$.

\begin{proposition}\label{prop:unit-curvature}
Let $e$ be the identity element of $A=\mathfrak g'/\mathfrak h$, and let $x\in V=\mathfrak g'\cap\mathfrak h^\perp$ be a lift of $e$. Set $Z=\frac{x-\sqrt{-1}Jx}{2}, P=\operatorname{ad}_{Jx}\big|_{\mathcal E}$. With respect to the orthogonal decomposition $\mathfrak g^{1,0}=\mathcal E\oplus\mathcal Q$, there exists a linear map $K:\mathcal Q\to\mathcal E$ such that the Chern curvature operator $\mathscr R=R^c(Z,\overline Z)$ has diagonal blocks
\begin{align}
 \mathscr R_{\mathcal E\mathcal E}
 &=\frac14[P,P^*]+KK^*-\frac14(P+P^*),\label{eq:unit-E}\\
 \mathscr R_{\mathcal Q\mathcal Q}
 &=-K^*K-\frac12 I_m.\label{eq:unit-Q}
\end{align}
In particular,
\begin{align}
 \tr_{\mathcal E}\mathscr R&=\|K\|^2+\frac m4>0,\label{eq:unit-positive}\\
 \rho:=\Ric^{(1)}(Z,\overline Z)&=\tr\mathscr R=-\frac m4<0,\label{eq:unit-Ricci}\\
 N:=g(\mathscr RZ,\overline Z)&=-\frac12|Z|^2-\|KZ\|^2<0.\label{eq:unit-H}
\end{align}
Here $I_m$ denotes the identity endomorphism of $\mathcal Q$, and all displayed block traces are complex traces. Adjoints and Hilbert--Schmidt norms are taken with respect to the restrictions of $g$; the vector $Z$ need not be unit.
\end{proposition}

\begin{proof}
By the integrability identity in \cite[proof of Proposition~4.1]{GuanGuo2026}, $\operatorname{ad}_{Jx}$ preserves $\mathfrak h$ and commutes with $J$ on $\mathfrak h$. Hence $P$ is a complex-linear endomorphism of $\mathcal E$. On the quotient, the unit property gives
\[
 [Jx,y]\equiv y\pmod{\mathfrak h},\qquad
 [Jx,Jy]\equiv0\pmod{\mathfrak h}\qquad(y\in\mathfrak g').
\]
For $Y=(y-\sqrt{-1}Jy)/2$, direct expansion gives
\[
 [\overline Z,Y]\equiv\frac{\sqrt{-1}}2y
 =\frac{\sqrt{-1}}2(Y+\overline Y)\pmod{\mathfrak h_{\mathbb C}}.
\]
For $U\in\mathcal E$, one has $[\overline Z,U]=(\sqrt{-1}/2)PU$. Let $K=\pi_{\mathcal E}\circ\nabla^c_{\overline Z}\big|_{\mathcal Q}$, where $\pi_{\mathcal E}$ is the orthogonal projection. Since $\nabla^c_{\overline Z}Y=[\overline Z,Y]^{1,0}$, the invariant connection operators are
\begin{equation}\label{eq:unit-connection}
 \mathsf B:=\nabla^c_{\overline Z}
 =\begin{pmatrix}\frac{\sqrt{-1}}2P&K\\0&\frac{\sqrt{-1}}2I_m\end{pmatrix},
 \qquad
 \mathsf A:=\nabla^c_Z=-\mathsf B^*
 =\begin{pmatrix}\frac{\sqrt{-1}}2P^*&0\\-K^*&\frac{\sqrt{-1}}2I_m\end{pmatrix}.
\end{equation}
The adjoint identity follows from metric compatibility and the constant metric coefficients of invariant fields.

Write $[Jx,x]=x+u$ with $u\in\mathfrak h$. Then $[Z,\overline Z]=-\frac{\sqrt{-1}}2(x+u)$. Lemma~\ref{lem:connection-h} gives $\nabla^c_u=0$. Also $x=Z+\overline Z$. Therefore
\begin{equation}\label{eq:unit-operator}
 \mathscr R=[\mathsf A,\mathsf B]
       +\frac{\sqrt{-1}}2(\mathsf A+\mathsf B).
\end{equation}
Multiplying the block matrices gives
\[
 [\mathsf A,\mathsf B]_{\mathcal E\mathcal E}
 =\frac14[P,P^*]+KK^*,\qquad
 [\mathsf A,\mathsf B]_{\mathcal Q\mathcal Q}=-K^*K.
\]
The last term in \eqref{eq:unit-operator} contributes $-(P+P^*)/4$ and $-I_m/2$, respectively. This proves \eqref{eq:unit-E} and \eqref{eq:unit-Q}. The real trace of $\operatorname{ad}_{Jx}$ on $\mathfrak g/\mathfrak h=A\oplus JA$ is $m$. Indeed, it acts as the identity on $A$ and as zero on $JA$. Its real trace on $\mathfrak h$ is $2\operatorname{Re}\tr P$. Unimodularity therefore gives
\begin{equation}\label{eq:unit-unimodular}
 m+2\operatorname{Re}\tr P=0.
\end{equation}
Taking traces in the diagonal blocks gives
\[
 \tr_{\mathcal E}\mathscr R=\|K\|^2-\tfrac12\operatorname{Re}\tr P
 =\|K\|^2+\tfrac m4,
 \qquad
 \tr_{\mathcal Q}\mathscr R=-\|K\|^2-\tfrac m2.
\]
Their sum is \eqref{eq:unit-Ricci}. Since $Z\in\mathcal Q$, its sectional numerator is given by \eqref{eq:unit-Q}. This proves \eqref{eq:unit-H}.
\end{proof}

\begin{proof}[Proof of Theorem~\ref{thm:pureIII-intro}]
Suppose that the first mixed curvature is constant. Proposition~\ref{prop:pureIII-constant} then makes it zero. Evaluate the zero equation at the vector $Z$ of Proposition~\ref{prop:unit-curvature} and multiply by $|Z|^4$: $\alpha\rho|Z|^2+\beta N=0$.

If $\beta=0$, then $\alpha\neq0$ and $\rho<0$. This is impossible. We may therefore assume $\beta\neq0$. Since $\rho<0$ and $N<0$,
\begin{equation}\label{eq:ratio-negative}
 \frac\alpha\beta=-\frac{N}{\rho|Z|^2}<0.
\end{equation}
For $U\in\mathcal E$ and real $t$, the nullity in Proposition~\ref{prop:curvature-null-h} implies
\[
 R^c(Z+tU,\overline{Z+tU})=\mathscr R,\qquad
 \Ric^{(1)}(Z+tU,\overline{Z+tU})=\rho.
\]
Since $Z\perp\mathcal E$, the zero mixed equation multiplied by $|Z+tU|^4$ becomes
\[
 \beta g(\mathscr R(Z+tU),\overline{Z+tU})
 +\alpha\rho\bigl(|Z|^2+t^2|U|^2\bigr)=0.
\]
The coefficient of $t^2$ is
\[
 \beta g(\mathscr RU,\overline U)+\alpha\rho|U|^2=0.
\]
Summing over a unitary basis of $\mathcal E$ gives
\[
 \beta\tr_{\mathcal E}\mathscr R+\alpha r\rho=0,
 \qquad
 \frac\alpha\beta=-\frac{\tr_{\mathcal E}\mathscr R}{r\rho}>0.
\]
This contradicts \eqref{eq:ratio-negative}.
\end{proof}

\begin{theorem}\label{thm:quadratic-gap}
In the setting of Proposition~\ref{prop:unit-curvature}, let $D$ be an arbitrary complex sesquilinear form on $\mathfrak g^{1,0}$. For $\beta\neq0$ and $c\in\mathbb C$,
$
 \sup_{X\in\mathfrak g^{1,0},\, |X|=1}
 \left|\beta H^c(X)+D(X,\overline X)-c\right|
 \ \ge\ \frac{|\beta|}{8|Z|^2}
           \left(\frac12+\frac{m}{4r}\right)$.
Consequently, on any Lie group endowed with this left-invariant Hermitian metric, and on any quotient by a discrete subgroup acting by left translations, each of the four Chern mixed curvatures fails to be pointwise direction-independent for every conformal metric in the invariant conformal class. The constant $1/8$ in this estimate is sharp within the stated class of Lie algebras.
\end{theorem}

\begin{proof}
Set $z=Z/|Z|$. By \eqref{eq:unit-positive}, averaging over a unitary basis of $\mathcal E$ gives a unit vector $u\in\mathcal E$ such that $g(R^c(z,\overline z)u,\overline u)\ge\frac{m}{4r|Z|^2}$. By \eqref{eq:unit-H}, $H^c(z)\le-\frac{1}{2|Z|^2}$. Set $x_\pm=(z\pm u)/\sqrt2$. The nullity in Proposition~\ref{prop:curvature-null-h} gives
\[
R^c(x_\pm,\overline{x_\pm})=R^c(z,\overline z)/2,
\qquad H^c(u)=0.
\]
Hence
\begin{equation}\label{eq:gap-fourpoint}
H^c(x_+)+H^c(x_-)-H^c(z)-H^c(u)=\frac{g(R^c(z,\overline z)u,\overline u)-H^c(z)}{2}.
\end{equation}
For $D(X,\overline X)$ and for any constant, the same four-term expression vanishes:
\[
D(x_+,\overline{x_+})+D(x_-,\overline{x_-})-D(z,\overline z)-D(u,\overline u)=0.
\]
Let $L=\sup_{|X|=1}|\beta H^c(X)+D(X,\overline X)-c|$. By \eqref{eq:gap-fourpoint} and the triangle inequality,
\[
4L\ge \frac{|\beta|(g(R^c(z,\overline z)u,\overline u)-H^c(z))}{2}.
\]
Thus
\[
L\ge \frac{|\beta|(g(R^c(z,\overline z)u,\overline u)-H^c(z))}{8}.
\]
Moreover,
\[
g(R^c(z,\overline z)u,\overline u)-H^c(z)\ge \frac{m}{4r|Z|^2}+\frac{1}{2|Z|^2}
=\frac{1}{|Z|^2}\left(\frac12+\frac{m}{4r}\right).
\]
Therefore
\[
L\ge \frac{|\beta|}{8|Z|^2}
\left(\frac12+\frac{m}{4r}\right).
\]
This proves the stated bound.

Write $\widetilde g=e^{2F}g$ for a conformal change of the invariant metric. On the original unit sphere, the transformation formulas \eqref{eq:conf1}--\eqref{eq:conf34} give
\[
e^{2F}\cC^{(k)}_{\alpha,\beta}(\widetilde g)(X)
=\beta H^c_g(X)+\alpha\Ric^{(k)}_g(X,\overline X)
 -2\gamma_k\,\partial\bar\partial F(X,\overline X)
 -2\alpha\delta_k\,\Delta_g F,
\]
where
\[
\gamma_k=
\begin{cases}
n\alpha+\beta,&k=1,\\
\beta,&k=2,\\
\alpha+\beta,&k=3,4,
\end{cases}
\qquad
\delta_k=
\begin{cases}
1,&k=2,\\
0,&k\ne2.
\end{cases}
\]
The last terms are sesquilinear in $X$ at the point (apart from the scalar term), hence they can be absorbed into $D$. The bound therefore applies to every conformal metric.

For sharpness, take $m=r=1$ in Remark~\ref{rem:pureIII-example} with the two complex lines orthogonal. Then $K=0$, $P=-I/2$, and $R^c(z,\overline z)$ is diagonal with entries
\[
g(R^c(z,\overline z)u,\overline u)=\frac{1}{4|Z|^2}\quad\text{on }\mathcal E,
\qquad
H^c(z)=-\frac{1}{2|Z|^2}\quad\text{on }\mathcal Q.
\]
In particular, $H^c(z)=-2g(R^c(z,\overline z)u,\overline u)$. For unit $X$, put $s=|g(X,\overline z)|^2$. Nullity gives
\[
H^c(X)=H^c(z)s^2+as(1-s),
\qquad
\Ric^{(1)}(X,\overline X)=(g(R^c(z,\overline z)u,\overline u)+H^c(z))s.
\]
Take $D=-2\beta\Ric^{(1)}$ and $c=\beta(g(R^c(z,\overline z)u,\overline u)-H^c(z))/8$. The error is
\begin{equation}\label{eq:gap-sharp-error}
\beta H^c(X)+D(X,\overline X)-c
=\beta(g(R^c(z,\overline z)u,\overline u)-H^c(z))\left(s(1-s)-\frac18\right).
\end{equation}
Since $\max_{0\le s\le1}\lvert s(1-s)-1/8\rvert=1/8$, the maximum absolute value of \eqref{eq:gap-sharp-error} is $\lvert\beta\rvert\bigl(g(R^c(z,\overline z)u,\overline u)-H^c(z)\bigr)/8$. Here $g(R^c(z,\overline z)u,\overline u)-H^c(z)=3/(4|Z|^2)$. Hence this maximum equals $3\lvert\beta\rvert/(32|Z|^2)$, which is exactly the stated lower bound for $m=r=1$.
\end{proof}

\begin{proposition}\label{prop:split-nonpure}
Let $(\mathfrak g,J,g)=(\mathfrak s,J_{\mathfrak s},g_{\mathfrak s})\oplus(\mathfrak f,J_{\mathfrak f},g_{\mathfrak f})$ be an orthogonal direct product of Hermitian Lie algebras. Suppose that $\mathfrak s$ is a nonabelian unimodular two-step solvable Lie algebra of pure type III. Then $g$ cannot have constant first Chern mixed curvature for any $(\alpha,\beta)\in\mathbb R^2\setminus\{(0,0)\}$.
\end{proposition}

\begin{proof}
The Chern connection and its curvature split as products. For every $X\in\mathfrak s^{1,0}$, every curvature term carrying an index in the $\mathfrak f$-factor vanishes. Hence $H^c_g(X)=H^c_{g_{\mathfrak s}}(X), \Ric^{(1)}_g(X,\overline X)=\Ric^{(1)}_{g_{\mathfrak s}}(X,\overline X)$. Therefore
\begin{equation}\label{eq:split-mixed}
\cC_{\alpha,\beta}^{g}(X)=\cC_{\alpha,\beta}^{g_{\mathfrak s}}(X)
\qquad (X\in\mathfrak s^{1,0}).
\end{equation}
If the first mixed curvature of $g$ is constant, then \eqref{eq:split-mixed} implies that the first mixed curvature of $g_{\mathfrak s}$ is constant with the same value. This contradicts Theorem~\ref{thm:pureIII-intro}.
\end{proof}

\section{First mixed curvature on two-step solvable algebras}\label{sec:all-two-step}
We now remove the pure-type hypothesis. The pure type III computation used the fact that $\mathfrak h$ is an ideal. In the present setting, the curvature equation will yield a smaller ideal for a trace estimate and a larger ideal for passing to a quotient. We use the holomorphic sectional curvature theorem of Guan--Guo in the case where the first Chern--Ricci tensor vanishes. The algebraic background is developed in \cite[Lemma~2.4 and Propositions~2.20, 5.2]{FusiGentili2026} and \cite[Section~5]{GuanGuo2026}.

\begin{theorem}\label{thm:all-two-step}
Let $(\mathfrak g,J,g)$ be a unimodular two-step solvable Hermitian Lie algebra with nonzero derived ideal $\mathfrak g'\neq0$. Assume that $\alpha\beta\neq0$. If the first Chern mixed curvature $\cC^{(1)}_{\alpha,\beta}$ is constant, then $\mathfrak g'$ is $J$-invariant, i.e. $J\mathfrak g'=\mathfrak g'$, and the constant curvature value is zero; moreover, the Hermitian metric $g$ is Chern-flat.
\end{theorem}

\begin{proof}
Set $\mathfrak h=\mathfrak g'\cap J\mathfrak g'$ and $A=\mathfrak g'/\mathfrak h$. For $x=[v]\in A$, define $D_x=\operatorname{ad}_{Jv}\big|_{\mathfrak g'}$. This is independent of the lift because $\mathfrak g'$ is abelian. For $u\in\mathfrak h$, integrability gives $[Jv,Ju]=J[Jv,u]$. Thus $D_x$ preserves $\mathfrak h$ and commutes with $J$ on $\mathfrak h$. Let $P_x$ be its restriction to $\mathfrak h^{1,0}$, and let $L_x$ be its action on $A$. For $v,v'\in\mathfrak g'$, integrability implies that both $[Jv,Jv']$ and $[Jv,v']-[Jv',v]$ belong to $\mathfrak h$. Hence the product $x\circ y=L_xy$ is commutative. The Jacobi identity implies that all adjoint maps restricted to $\mathfrak g'$ commute. Therefore $L_xL_y=L_yL_x$. Associativity follows:
\[
(x\circ y)\circ z=L_zL_xy=L_xL_zy=x\circ(y\circ z).
\]
Write $xy=x\circ y$ and $\tau(x)=\tr L_x$.

\smallskip
\noindent\emph{The trace formula.}
All connection matrices below act on invariant fields of type $(1,0)$. Set
\[
B_X=\nabla^c_{\overline X}\big|_{\mathfrak g^{1,0}},
\qquad\text{so}\qquad
\nabla^c_X=-B_X^*.
\]
For real $v\in\mathfrak g'$, put $z=(v-\sqrt{-1}Jv)/2$. Relative to the flag $\mathfrak h^{1,0}\subset(\mathfrak g'+J\mathfrak g')^{1,0}\subset\mathfrak g^{1,0}$, formula~\eqref{eq:Chern-01} gives upper triangular blocks for $B_z$. Their diagonal entries are $\sqrt{-1}P_x/2$, $\sqrt{-1}L_x/2$, and $0$. The middle quotient identifies with $A_{\mathbb C}$ via
\[
[v']\longmapsto\left[\frac{v'-\sqrt{-1}Jv'}2\right]
\]
extended complex linearly. Unimodularity gives $2\operatorname{Re}\tr P_x=-\tau(x)$. Hence
\begin{equation}\label{eq:general-trace}
 \tr\nabla^c_v=\frac{\sqrt{-1}}2\tau(x),\qquad
 \Ric^{(1)}(X,\overline X)=-\tr\nabla^c_{[X,\overline X]},\qquad
 \Ric^{(1)}(z,\overline z)=-\frac14\tau(x^2).
\end{equation}
The middle formula follows by taking the trace of the curvature operator, whose commutator has trace zero. The last formula uses
$[z,\overline z]=-\frac{\sqrt{-1}}2[Jv,v]$. Extend $P,L,\tau$ complex linearly. Then the first formula of \eqref{eq:general-trace} also holds on $(\mathfrak g')_{\mathbb C}$. The compression of $\nabla^c_v$ to $\mathfrak h^{1,0}$ for complex $v$ is $\sqrt{-1}\bigl(P_x+P_{\overline x}^*\bigr)/2$.

We use the identity
\begin{equation}\label{eq:general-numerator}
 N(X):=|X|^4H^c(X)=\|B_X^*X\|^2-\|B_XX\|^2
 -g(\nabla^c_{[X,\overline X]}X,\overline X).
\end{equation}
If $A$ is nilpotent, then $\tau=0$ and $\Ric^{(1)}=0$. The hypothesis then reduces to constant $H^c$. Hence \cite[Corollary~5.6]{GuanGuo2026} gives $J\mathfrak g'=\mathfrak g'$. The Lie-algebra formulation following Theorem~1 of Huang--Zheng \cite{HuangZheng2025} then gives Chern flatness. Suppose that $A$ is not nilpotent. Its powers stabilize: $A^k=A^{k+1}=\cdots\neq0$.

Since $(A^k)^2=A^k$, Lemma~\ref{lem:unit} gives a unit $e$ of $A^k$. In particular, $e^2=e, \tau(e)=\operatorname{rank}L_e>0$.
The same argument gives a nonzero idempotent in every nonnilpotent finite-dimensional commutative associative algebra over $\mathbb R$ or $\mathbb C$. Since $D_e$ has trace zero and induces $L_e$ on $A$, its real spectral subspace $E$ for eigenvalues of negative real part is nonzero. Moreover, $E\subset\mathfrak h$ and $E$ is $J$-invariant. Indeed, the spectrum on the quotient is contained in $\{0,1\}$, and the real trace on $\mathfrak h$ is $-\tau(e)<0$. On $\mathfrak h$, the operator commutes with $J$. The subspace $E$ is an ideal because the adjoint actions on $\mathfrak g'$ commute with $D_e$. Choose a lift $v\perp\mathfrak h$ of $e$, and fix $z=(v-\sqrt{-1}Jv)/2$. By \eqref{eq:general-trace}, $\Ric^{(1)}$ vanishes on $\mathfrak h^{1,0}$ and is negative at $z$.

Divide the constant equation by $\beta$. Write it as $H^c(X)+t\,\Ric^{(1)}(X,\overline X)/|X|^2=c$, where $t=\alpha/\beta$.
Take a unitary basis of $E^{1,0}$ and its conjugate. In a unitary frame $(w_a)$ of $\mathfrak g^{1,0}$, integrability implies that the restriction of $\operatorname{ad}_{w_a}$ to $E_{\mathbb C}$ has the form
\[
\begin{pmatrix}
D_a'&Z_a\\
0&D_a''
\end{pmatrix}.
\]
Commuting with $\operatorname{ad}_{\overline w_b}$ and tracing the upper left block gives $\tr(Z_a\overline{Z_b})=0$. For $u\in E^{1,0}$ we have $[u,\overline u]=0$, $B_uu=0$ and $B_uw_a=-Z_a\overline u$. Thus \eqref{eq:general-numerator} yields $c|u|^4=\sum_a|u^*Z_a\overline u|^2$. The right side shows $c\ge0$. Put $d=\dim_{\mathbb C}E^{1,0}$. If $c>0$, comparing the coefficients of the monomials $u_iu_j\overline u_k\overline u_\ell$ shows that the symmetric parts of the $Z_a$ span all symmetric matrices. The coefficient matrix on the left in the degree-two monomial basis is positive definite. On the right it is a Gram matrix. On the other hand, projection onto skew-symmetric matrices is injective on $\operatorname{span}_{\mathbb C}\{Z_a\}$. Indeed, $\tr(Z\overline Z)=0$ on this span, and $\tr(Z\overline Z)=\|Z\|^2$ for symmetric $Z$. This contradicts
\[
\frac{d(d+1)}2>\frac{d(d-1)}2.
\]
Hence $c=0$. Therefore each $Z_a$ is skew-symmetric, and $0=\tr(Z_a\overline{Z_a})=-\|Z_a\|^2$. It follows that $B_u=0\qquad\text{for every }u\in E^{1,0}$. Its adjoint also vanishes. Since $E$ is an ideal, the bracket term has direction in $E_{\mathbb C}$. Hence
\[
R^c(u,\overline X)=R^c(X,\overline u)=0
\qquad\text{for all }X.
\]
Relative to $E^{1,0}$ and its orthogonal complement, $B_z$ has first diagonal block $\sqrt{-1}P_e|_{E^{1,0}}/2$, upper right block $K$, and zero lower left block. For $u\in E^{1,0}$ we therefore have $R^c(z+su,\overline{z+su})=R^c(z,\overline z)$. After clearing denominators in the zero mixed equation, the coefficient of $|s|^2$ is
\[
g(R^c(z,\overline z)u,\overline u)
+t\Ric^{(1)}(z,\overline z)|u|^2=0.
\]
Sum over a unitary basis and take the trace of the upper left curvature block, as in \eqref{eq:unit-operator}. This gives
\[
0<\|K\|^2-\frac12\operatorname{Re}\tr\bigl(P_e|_{E^{1,0}}\bigr)
=\tr_{E^{1,0}}R^c(z,\overline z)
=\frac{td}4\tau(e).
\]
Here the bracket term uses $[z,\overline z]\equiv-\frac{\sqrt{-1}}2v\pmod{\mathfrak h_{\mathbb C}}$, whose connection has zero compression to $\mathfrak h^{1,0}$. In particular, $t>0$. Let $N_A$ be the ideal of nilpotent elements of $A$, and fix $w\in\mathfrak g^{1,0}$. Define
\[
\Phi:\mathfrak h^{1,0}\longrightarrow A_{\mathbb C},
\qquad
u\longmapsto[u,\overline w]\bmod\mathfrak h_{\mathbb C}.
\]
By Jacobi,
\[
\Phi P_x=L_x\Phi.
\]
Indeed $[u,[Jv,\overline w]]=0$ for $v\in\mathfrak g'$ and $x=[v]$. Thus the image of $\Phi$ is an ideal. For every $u\in\mathfrak h^{1,0}$ we have $[u,\overline u]=0$ and $B_uu=0$. Since $\Ric^{(1)}(u,\overline u)=0$ and $c=0$, \eqref{eq:general-numerator} also gives $B_u^*u=0$.

For $X=u+sw$, both squared norms in \eqref{eq:general-numerator} are $O(|s|^2)$. In $N(X)+t\Ric^{(1)}(X,\overline X)|X|^2=0$,
the coefficient of $\overline s$ comes only from $[u,\overline w]$, since $[u,\overline u]=0$. The compression formula after \eqref{eq:general-trace} gives
\[
g\bigl((P_y+P_{\overline y}^*+t\tau(y)I)u,\overline u\bigr)=0,
\qquad y=\Phi u.
\]
If the image contains a nonnilpotent element, it contains a nonzero idempotent $f$. Replacing $f$ by $f\overline f$ when this is nonzero, we can arrange $f\overline f=\delta f, \delta=0\ \text{or}\ 1$.

Take $u\perp\ker\Phi$ with $\Phi u=f$. Then $P_fu-u\in\ker\Phi, P_{\overline f}u-\delta u\in\ker\Phi$. This forces
$(1+\delta+t\operatorname{rank}L_f)|u|^2=0$, a contradiction. Thus $\operatorname{im}\Phi\subset(N_A)_{\mathbb C}$, since the real and imaginary parts of a nilpotent element are nilpotent by commutativity.

Let $I$ be the inverse image of $N_A$ in $\mathfrak g'$. The preceding inclusion, its conjugate and integrability give
$[\mathfrak g,\mathfrak h]\subset I$. Indeed, brackets of two $(1,0)$-vectors take values in $\mathfrak h^{1,0}$ by integrability, and the mixed brackets are covered by $\Phi$ and its conjugate. Put $S=A/N_A$, with projection $\pi$. Its unit is $1_S=\pi(e)$. For every $x\in A$, $(x-ex)^k=x^k-ex^k=0$. Also $S\neq0$ because $e$ is a nonzero idempotent. For $w\in\mathfrak g$, the map $v\longmapsto[w,v]\bmod I$ on $\mathfrak g'$ descends to $T_w:A\to S$. Each $D_x$ preserves $I$ because $L_x$ preserves $N_A$. Thus $D_x$ induces multiplication by $\pi(x)$ on $S$. Commutation with $\operatorname{ad}_w$ gives $T_w(xy)=\pi(x)T_w(y)=\pi(y)T_w(x)$. Taking $x=e$ shows that $T_w(y)=d_w\pi(y)$ for some $d_w\in S$. Therefore $I$ is an ideal. So is $I+JI$, since $[w,Jv]+[Jw,v]\in\mathfrak h$ by integrability for $v\in I$.

The quotient by $I+JI$ has derived algebra $S$, because $\mathfrak g'\cap JI=\mathfrak h\subset I$. Its derived algebra is totally real, since $I\subset\mathfrak g'$ and $\mathfrak g'\cap J\mathfrak g'=\mathfrak h$.
Thus the complex structure on this quotient is abelian by integrability. For $w$ in a $J$-invariant complement to $S+JS$, we have
\[
[w,x]=d_wx,\qquad [w,Jx]=-d_{Jw}x
\qquad(x\in S).
\]
Replacing $w$ by $w-d_{Jw}-Jd_w$ gives a $J$-invariant complement commuting with $S+JS$. Its brackets lie in $S$ and commute with $J1_S$ by Jacobi. Hence they vanish. We obtain a complex-linear Lie algebra quotient onto $S\oplus JS$.

Equip this quotient with the induced metric. Lift $\zeta=(1_S-\sqrt{-1}J1_S)/2$ horizontally to $X$. horizontally to $X$. Formula~\eqref{eq:Chern-01} shows that every $B_Y$ preserves the kernel and descends to the quotient connection in direction $\overline Y$. Write $\widehat R$ for the curvature of the quotient metric. Since $[J1_S,y]=y (y\in S)$, the quotient connection in the $\overline\zeta$ direction acts by $\sqrt{-1}\operatorname{Id}/2$. With the kernel first in the orthogonal splitting, we obtain
\[
B_X=
\begin{pmatrix}
*&K'\\
0&\frac{\sqrt{-1}}2\operatorname{Id}
\end{pmatrix},
\]
and
\[
R^c(X,\overline X)_{\mathrm{hor}}
=\widehat R(\zeta,\overline\zeta)-(K')^*K'
=-\frac12\operatorname{Id}-(K')^*K'.
\]
Indeed, the horizontal block of $[-B_X^*,B_X]$ contributes $-(K')^*K'$. The bracket term descends by metric compatibility and
$[\zeta,\overline\zeta]=-\sqrt{-1}\,1_S/2$. Thus $H^c(X)<0$. Also $\tau$ vanishes on $N_A$, and $[X,\overline X]$ projects to $-\sqrt{-1}\,1_S/2$. Using \eqref{eq:general-trace} upstairs with the lift $e$ gives
\[
\Ric^{(1)}(X,\overline X)=-\frac14\tau(e)<0.
\]
This contradicts the zero equation with $t>0$.
\end{proof}

\begin{corollary}\label{cor:two-step-conformal}
Let $M=\Gamma\backslash G$ be a compact connected solvmanifold associated with a two-step solvable Lie group $G$ endowed with a left-invariant complex structure, and let $h$ be a left-invariant Hermitian metric on $M$, where $\dim_{\mathbb C}M=n\ge 2$. Let $g=e^{2F}h$ for $F\in C^\infty(M,\mathbb R)$, and assume $\alpha\beta\neq 0$. Then the first Chern mixed curvature $\cC^{(1)}_{\alpha,\beta}(g)$ is pointwise isotropic, i.e. independent of the nonzero tangent direction at each point, if and only if $h$ is Chern-flat and either $F$ is constant or $n\alpha+\beta=0$. In all these cases, $\cC^{(1)}_{\alpha,\beta}(g)=0$.
\end{corollary}

\begin{proof}
Let $d\nu$ be the normalized volume measure of $h$. For an invariant $(1,0)$-field $X\neq0$, $(\partial\bar\partial F)(X,\overline X)=X(\overline X F)-[X,\overline X]^{0,1}F$. The lattice implies unimodularity. Hence every invariant real field is divergence-free. The bracket projection is also invariant. Therefore both terms integrate to zero. Since $|X|_h$ is constant, it follows that
\[
\int_M q_F(X)\,d\nu=0.
\]
Integrating \eqref{eq:conf1} gives
\begin{equation}\label{eq:two-step-integral}
 \cC^{(1)}_{\alpha,\beta}(h)(X)
 =\int_M e^{2F}\cC^{(1)}_{\alpha,\beta}(g)(X)\,d\nu.
\end{equation}
Assume that $\cC^{(1)}_{\alpha,\beta}(g)$ is pointwise direction-independent. Then the right-hand side of \eqref{eq:two-step-integral} is independent of the invariant field $X$. Invariant fields realize every tangent direction. Hence $\cC^{(1)}_{\alpha,\beta}(h)$ is constant. Theorem~\ref{thm:all-two-step} gives that $h$ is Chern-flat; in the abelian case this is automatic. Theorem~\ref{thm:balanced-intro} then gives the restriction on $F$. Conversely, \eqref{eq:conf1} gives vanishing in both cases.
\end{proof}

\section{Minimal-Gauduchon rigidity and further consequences}\label{sec:MG-main}\label{sec:MG-structure}
Let $(M^{2n},J,g,\theta)$ satisfy the compactness and $\nabla^{1/3}$-parallelism hypotheses of Theorem~\ref{thm:MG-direction-intro}. Recall that $d\omega=\theta\wedge\omega, d\theta=0$. Set $A=\theta^\sharp$ and $B=JA$, and adopt the convention $J\eta(X)=-\eta(JX)$ for one-forms. Suppose that $V$ is a nonzero $\nabla^{1/3}$-parallel vector field. Since Gauduchon connections are metric and Hermitian, $V$ has constant norm and $JV$ is also parallel. Normalize $|V|=1$, and put $v=V^\flat, w=(JV)^\flat, a=\theta(V), b=\theta(JV)$.

We use $a=b=0$ from Moroianu--Perri \cite[Theorem~1.2(iv)]{MoroianuPerri2026}. Their equations (62)--(63) yield the first-order formulas below.

\begin{proposition}\label{prop:MG-structural}
Assume the hypotheses of Theorem~\ref{thm:MG-direction-intro}. Then the following identities hold:
\begin{align}
dv
&=\frac{1}{3}\theta\wedge v,
\qquad
dw=\frac{1}{3}\theta\wedge w,
\qquad
\delta v=\delta w=0,
\label{eq:MG-dvdw}
\\
\nabla_XV
&=-\frac{1}{6}J\theta(X)JV
  -\frac{1}{6}w(X)B
  -\frac{1}{3}v(X)A,
\label{eq:MG-nablaV}
\\
\nabla_XJV
&=\frac{1}{6}J\theta(X)V
  +\frac{1}{6}v(X)B
  -\frac{1}{3}w(X)A.
\label{eq:MG-nablaJV}
\end{align}
In particular,
\begin{equation}\label{eq:MG-special}
\left\{
\begin{gathered}
\begin{aligned}
 \nabla_VV&=-\frac13A,
 &\qquad \nabla_{JV}V&=-\frac16B,\\
 \nabla_VJV&=\frac16B,
 &\qquad \nabla_{JV}JV&=-\frac13A,
\end{aligned}\\[4pt]
 [V,JV]=\nabla_VJV-\nabla_{JV}V=\frac13B.
\end{gathered}
\right.
\end{equation}
Moreover,
\begin{equation}\label{eq:MG-norms}
 |\nabla v|^2=\frac16|\theta|^2,
 \qquad
 |dv|^2=\frac19|\theta|^2.
\end{equation}
\end{proposition}

\begin{proof}
Substitute $t=\frac13$ and $a=b=0$ into the Gauduchon connection formula in \cite[Section~7]{MoroianuPerri2026}. This gives \eqref{eq:MG-dvdw}--\eqref{eq:MG-nablaJV}. Evaluating \eqref{eq:MG-nablaV}--\eqref{eq:MG-nablaJV} at $X=V,JV$ gives \eqref{eq:MG-special}.

Since $JV\perp A$, $JV\perp B$, $A\perp B$, $|v|=|w|=1$, and $|A|=|B|=|\theta|$, equation~\eqref{eq:MG-nablaV} yields
\[
\begin{aligned}
 |\nabla v|^2
 &=|\nabla V|^2\\
 &=\frac1{36}|J\theta|^2
  +\frac1{36}|w|^2|B|^2
  +\frac19|v|^2|A|^2\\
 &=\left(\frac1{36}+\frac1{36}+\frac19\right)|\theta|^2
 =\frac16|\theta|^2.
\end{aligned}
\]
Moreover,
\[
 |dv|^2
 =\frac19|\theta\wedge v|^2
 =\frac19\bigl(|\theta|^2|v|^2-\langle\theta,v\rangle^2\bigr)
 =\frac19|\theta|^2.
\]
This proves \eqref{eq:MG-norms}.
\end{proof}

\subsection{Curvature in the parallel direction}\label{sec:MG-curvature}
Use the curvature convention fixed after \eqref{eq:Riem-mixed-intro}. Set $q=|\theta|^2$.

\begin{proposition}\label{prop:MG-H}
The holomorphic sectional curvature in the distinguished direction is
\[
 R^g(V,JV,JV,V)=-\frac7{36}q.
\]
\end{proposition}

\begin{proof}
By \eqref{eq:MG-special},
\[
 R^g(V,JV)JV
 =-\frac13\nabla_VA-\frac16\nabla_{JV}B-\frac13\nabla_BJV.
\]
Metric compatibility and the orthogonality of $A,B$ to $V$ give
\[
\begin{aligned}
 g(\nabla_VA,V)&=-g(A,\nabla_VV)=\frac13q,\\
 g(\nabla_{JV}B,V)&=-g(B,\nabla_{JV}V)=\frac16q,\\
 g(\nabla_BJV,V)&=-g(JV,\nabla_BV)=\frac16q.
\end{aligned}
\]
Therefore
\[
 R^g(V,JV,JV,V)
 =-\frac19q-\frac1{36}q-\frac1{18}q
 =-\frac7{36}q.
\]
\end{proof}

\begin{proposition}\label{prop:MG-Ric}
The Ricci curvature in the distinguished direction is
\[
 \Ric^g(V,V)=\frac13\delta\theta-\frac1{18}q.
\]
\end{proposition}

\begin{proof}
Let $\Delta=d\delta+\delta d$ be the Hodge Laplacian. Since $\delta v=0$ and $dv=\frac13\theta\wedge v$, we get
$\Delta v=\frac13\delta(\theta\wedge v)$. At a point, take a geodesic orthonormal frame. A direct contraction gives
\begin{equation}\label{eq:MG-codiff}
 \langle\delta(\theta\wedge v),v\rangle
 =\delta\theta+(\nabla_V\theta)(V).
\end{equation}
Because $\theta(V)=0$,
\[
 (\nabla_V\theta)(V)=-\theta(\nabla_VV)=\frac13q.
\]
Hence
\begin{equation}\label{eq:MG-laplacian}
 \langle\Delta v,v\rangle=\frac13\delta\theta+\frac19q.
\end{equation}
The Weitzenb?ck formula for one-forms is $\Delta v=\nabla^*\nabla v+\Ric^g(v)$. Since $|v|=1$,
\[
 \langle\nabla^*\nabla v,v\rangle=|\nabla v|^2.
\]
Combining \eqref{eq:MG-norms} and \eqref{eq:MG-laplacian} gives
\[
 \Ric^g(V,V)
 =\frac13\delta\theta+\frac19q-\frac16q
 =\frac13\delta\theta-\frac1{18}q.
\]
\end{proof}

\begin{proof}[Proof of Theorem~\ref{thm:MG-direction-intro}]
By Propositions~\ref{prop:MG-H} and \ref{prop:MG-Ric}, $H^g(V)=-\frac7{36}|\theta|^2, \Ric^g(V,V)=\frac13\delta\theta-\frac1{18}|\theta|^2$. Since $M$ is compact, $\int_M\delta\theta\,d\mu_g=0$. Hence
\begin{equation}\label{eq:MG-proof-integral}
 \int_M\Ric^g(V,V)\,d\mu_g
 =-\frac1{18}\int_M|\theta|^2\,d\mu_g.
\end{equation}
If $H^g(V)\ge0$, then $0\le -7|\theta|^2/36$. Since $|\theta|^2\ge0$, it follows that $|\theta|^2\equiv0$. If $\Ric^g(V,V)\ge0$, then by \eqref{eq:MG-proof-integral},
\[
 0\le\int_M\Ric^g(V,V)\,d\mu_g
 =-\frac1{18}\int_M|\theta|^2\,d\mu_g\le0.
\]
Therefore $|\theta|^2\equiv0$. Thus in either case $\theta=0$. Then $d\omega=\theta\wedge\omega=0$. Hence $g$ is K\"ahler.
\end{proof}
Evaluate a constant Riemannian mixed curvature at $V$. This gives
\begin{equation}\label{eq:MG-pointwise-c}
 c=\frac\alpha3\delta\theta
 -\frac{2\alpha+7\beta}{36}|\theta|^2.
\end{equation}
Thus
\begin{equation}\label{eq:MG-energy}
 36c\Vol(M,g)
 =-(2\alpha+7\beta)\int_M|\theta|^2\,d\mu_g.
\end{equation}

The structural equations and the Jacobi identity yield a Hessian identity. It is stated below.

\begin{lemma}\label{lem:MG-Hessian-bracket}
Let $S=\nabla\theta$, $A=\theta^\sharp$, $B=JA$, and $q=|\theta|^2$. Under the geometric assumptions of Theorem~\ref{thm:MG-direction-intro},
\begin{equation}\label{eq:MG-bracket-Hessian}
 S(B,B)-S(A,A)=\frac23q^2.
\end{equation}
\end{lemma}

\begin{proof}
Since $d\theta=0$, $S$ is symmetric. Differentiate $\theta(V)=\theta(JV)=0$. Use \eqref{eq:MG-nablaV}--\eqref{eq:MG-nablaJV}. This gives
\[
 S(X,V)=-\theta(\nabla_XV)=\frac q3v(X),
 \qquad
 S(X,JV)=-\theta(\nabla_XJV)=\frac q3w(X).
\]
Consequently $\nabla_VA=qV/3$ and $\nabla_{JV}A=qJV/3$. The same structural equations give $\nabla_AV=\nabla_AJV=0$. Hence
\begin{equation}\label{eq:MG-brackets-A}
 [V,A]=\frac q3V,\qquad [JV,A]=\frac q3JV,
 \qquad V(q)=JV(q)=0.
\end{equation}
We use the bracket identity $[B,A]=2qB/3$ of Moroianu--Perri \cite[(65)--(70)]{MoroianuPerri2026}.

The lcK covariant-derivative formula is
\[
 (\nabla_XJ)Y
 =\frac12\bigl(g(X,Y)B-J\theta(Y)X
              +g(JX,Y)A-\theta(Y)JX\bigr).
\]
It gives $(\nabla_AJ)A=0$. Define $S^\sharp$ by $g(S^\sharp X,Y)=S(X,Y)$. Then $[B,A]=\nabla_BA-\nabla_AB=S^\sharp B-JS^\sharp A$. Pair this equality with $B=JA$. This proves \eqref{eq:MG-bracket-Hessian}.
\end{proof}

\begin{proof}[Proof of Theorem~\ref{thm:MG-Ricci-intro}]
Locally write $\theta=d\varphi$. Set $h=e^{-\varphi}g$. The LCK equation makes $h$ K\"ahler. The conformal Ricci formula in real dimension $2n$ \cite[Section~1.J]{Besse1987} is
\begin{equation}\label{eq:MG-conformal-Ricci}
 \Ric^h=\Ric^g+(n-1)S+\frac{n-1}{2}\theta\otimes\theta
 -\left(\frac12\delta\theta+\frac{n-1}{2}q\right)g.
\end{equation}
Here $\delta\theta=-\operatorname{div}_g A$. To verify the coefficients, substitute $f=-\varphi/2$ into
\[
 \Ric^{e^{2f}g}=\Ric^g-(2n-2)(\nabla^2f-df\otimes df)
 -(\operatorname{div}_g\nabla f+(2n-2)|df|^2)g.
\]
The tensors $\Ric^h$, $\Ric^g$, and $g$ are all $J$-invariant. The first is $J$-invariant because $h$ is K\"ahler. The second is $J$-invariant by hypothesis. Thus $S+\theta\otimes\theta/2$ is $J$-invariant. Evaluate on $A$ and $B=JA$. This gives
\begin{equation}\label{eq:MG-Ricci-Hessian}
 S(B,B)-S(A,A)=\frac12q^2.
\end{equation}
Here $\theta(A)=q$ and $\theta(B)=0$. Equations \eqref{eq:MG-bracket-Hessian} and \eqref{eq:MG-Ricci-Hessian} imply $q^2/6=0$ at every point. Therefore $\theta=0$. The metric is K\"ahler. All its Gauduchon connections coincide with $\nabla^g$. Hence $V$ is Levi-Civita parallel.
\end{proof}

\begin{corollary}\label{cor:MG-direction-independent}
Under the same geometric assumptions, if $\alpha\neq0$ and $\cM^g_{\alpha,\beta}$ is pointwise direction-independent, then $g$ is K\"ahler.  Its pointwise mixed-curvature value is zero.  If also $\beta\neq0$, then $g$ is flat.
\end{corollary}

\begin{proof}
Let $\cM_{\alpha,\beta}^{g}(X)=c(p), |X|=1$. Since $H^{g}(JX)=H^{g}(X)$, we have
\[
\begin{aligned}
0
&=\cM_{\alpha,\beta}^{g}(JX)
 -\cM_{\alpha,\beta}^{g}(X) \\
&=\alpha\bigl(
\Ric^{g}(JX,JX)-\Ric^{g}(X,X)
\bigr).
\end{aligned}
\]
Thus, as $\alpha\neq0$, $\Ric^{g}(JX,JX)=\Ric^{g}(X,X)$. Polarization yields
\[
\begin{aligned}
0
&=\Ric^{g}\bigl(J(X+Y),J(X+Y)\bigr)
  -\Ric^{g}(X+Y,X+Y)\\
&\quad-\Ric^{g}\bigl(J(X-Y),J(X-Y)\bigr)
  +\Ric^{g}(X-Y,X-Y)\\
&=4\bigl(\Ric^{g}(JX,JY)-\Ric^{g}(X,Y)\bigr),
\end{aligned}
\]
and hence $\Ric^{g}(JX,JY)=\Ric^{g}(X,Y)$. By Theorem~\ref{thm:MG-Ricci-intro}, $g$ is K\"ahler. For the parallel unit vector field $V$,
\[
R^{g}(\cdot,\cdot)V=0,
\qquad
\Ric^{g}(V,V)=H^{g}(V)=0.
\]
Therefore
\[
c(p)
=\cM_{\alpha,\beta}^{g}(V)
=\alpha\Ric^{g}(V,V)+\beta H^{g}(V)
=0.
\]
If $\beta\neq0$, Lemma~\ref{lem:Kahler-flat} gives $R^{g}=0$.
\end{proof}

\begin{lemma}\label{lem:Kahler-flat}
Let $(M,J,g)$ be K\"ahler and admit a unit parallel vector field $V$. If $\alpha\beta\neq0$ and $\cM^g_{\alpha,\beta}\equiv0$, then $g$ is flat.
\end{lemma}

\begin{proof}
Since $J$ is parallel, $JV$ is parallel. Hence $R^g$ vanishes whenever one of its entries lies in $\cP=\operatorname{span}\{V,JV\}$. Let $Y$ be a unit vector orthogonal to $\cP$. Set $X_u=\sqrt{1-u}\,V+\sqrt{u}\,Y, 0\le u\le1$. Curvature nullity along $\cP$ gives $\Ric^g(X_u,X_u)=u\,\Ric^g(Y,Y), H^g(X_u)=u^2H^g(Y)$. Therefore
\[
0=\cM^g_{\alpha,\beta}(X_u)
=\alpha u\,\Ric^g(Y,Y)+\beta u^2H^g(Y)
\]
for all $u$. Since $\alpha\beta\neq0$, comparing coefficients gives $\Ric^g(Y,Y)=0$ and $H^g(Y)=0$. Curvature nullity along $\cP$ then shows that $H^g$ vanishes in every direction. A K?hler curvature tensor is recovered from its holomorphic sectional curvature by polarization. Hence $R^g=0$.
\end{proof}

\begin{proof}[Proof of Theorem~\ref{thm:MG-mixed-intro}]
Corollary~\ref{cor:MG-direction-independent} yields $c=0$ and $R^g=0$. Thus the K\"ahler metric $g$ is flat. By Bieberbach's theorem, $M$ admits a finite cover $\widetilde M\to M$ with $\widetilde M$ diffeomorphic to a torus. Since $J$ is parallel, $J$ descends to $\widetilde M$. Hence $\widetilde M$ is a flat complex torus.
\end{proof}

For the corresponding statement in the setting of pure Levi--Civita holomorphic sectional curvature, see Chen--Zheng \cite[Theorem~2]{ChenZhengLC2026} and Chen--Li \cite[Theorem~1.3]{ChenLi2026}.

\begin{remark}\label{rem:MG-exceptional}
When $2\alpha+7\beta=0$ and $\beta\neq0$, Theorem~\ref{thm:MG-mixed-intro} implies flatness of the K?hler metric, since $\alpha=-7\beta/2\neq0$. At this parameter ratio, the energy identity \eqref{eq:MG-energy} yields $c=0$.

When $\alpha\beta\neq0$ and $2\alpha+7\beta\neq0$, the condition $\cM^g_{\alpha,\beta}(V)=c$ in the distinguished direction, together with the sign assumption $c(2\alpha+7\beta)\ge0$, forces $c=0$ and $\theta=0$ by \eqref{eq:MG-energy}. Pointwise direction-independence over all tangent directions then implies flatness.
\end{remark}

The divergence identity below contains a transverse trace term when $n\ge 3$. Work on $U=\{x\in M:q(x)=|\theta|^2(x)>0\}$.
Since $\theta(V)=\theta(JV)=0$, define $\cH=\langle V,JV,A,B\rangle^\perp$. Let $E_1,JE_1,\dots,E_{n-2},JE_{n-2}$ be a local unitary real frame of $\cH$. Define
\[
\tau_{\cH}=\sum_{\mu=1}^{n-2}dJ\theta(E_\mu,JE_\mu).
\]

\begin{proposition}\label{prop:MG-obstruction}
On $U$,
\begin{equation}\label{eq:MG-obstruction}
 \delta\left(\frac{\theta}{q}\right)
 =-\left(n-\frac{2}{3}\right)-\frac{\tau_{\cH}}{q}.
\end{equation}
For $n=2$, the transverse term is absent. In this case, $\delta(\theta/|\theta|^2)=-4/3$.
\end{proposition}

\begin{proof}
The LCK trace identity in \cite{MoroianuPerri2026} is
\begin{equation}\label{eq:MG-trace}
 -\delta\theta+(1-n)q
 =\frac12\sum_{j=1}^{2n}dJ\theta(e_j,Je_j).
\end{equation}
Take the adapted frame $V,JV,\frac{A}{\sqrt q},\frac{B}{\sqrt q}, E_1,JE_1,\dots,E_{n-2},JE_{n-2}$. The minimal-Gauduchon equations give
\[
 dJ\theta(V,JV)=-\frac13q,
 \qquad
 dJ\theta(A,B)=A(q)+\frac23q^2.
\]
By these identities, the right-hand side of \eqref{eq:MG-trace} equals
\[
 -\frac13q+\frac{A(q)}q+\frac23q+\tau_{\cH}
 =\frac{A(q)}q+\frac13q+\tau_{\cH}.
\]
Hence
\[
 \delta\theta+\frac{A(q)}q
 +\left(n-\frac23\right)q+\tau_{\cH}=0.
\]
Finally,
\[
 \delta\left(\frac{\theta}{q}\right)
 =\frac1q\delta\theta+\frac{A(q)}{q^2}.
\]
This proves \eqref{eq:MG-obstruction}.
\end{proof}

\begin{remark}
In complex dimension two, the surface argument of \cite{MoroianuPerri2026} integrates the last identity on a suitable cross-section and controls the discrete zero set of an induced Killing field. In higher dimensions, the first-order equations leave the sign of $\tau_{\cH}$ undetermined.

Compact non-K?hler globally conformally K?hler examples with minimal-Gauduchon parallel fields exist in every complex dimension \cite[Example~7.1 and Remark~7.2]{MoroianuPerri2026}.
\end{remark}

Control of the flux at the zero set of the Lee form turns the obstruction identity into a global vanishing criterion.

\begin{proposition}\label{prop:MG-flux}
Put $A=\theta^\sharp$, $q=|\theta|^2$, and Put $F_\cH=n-2/3+\tau_\cH/q$ on $U=\{q>0\}$. For every relatively compact smooth domain $\Omega\Subset U$,
\begin{equation}\label{eq:MG-flux-domain}
 \int_\Omega F_\cH\,d\mu_g
 =\int_{\partial\Omega}\left\langle\frac A q,\nu\right\rangle d\sigma,
\end{equation}
where $\nu$ is the outward unit normal. Suppose that some $\varepsilon_j\downarrow0$ are regular values of $q$ and
 \begin{equation}\label{eq:MG-flux-sign}
 A(q)\geq0\quad\hbox{on }\{q=\varepsilon_j\}.
 \end{equation}
 If, for some constant $\eta>0$,
 \begin{equation}\label{eq:MG-trace-gap}
 \tau_\cH\geq
 -\left(n-\frac23-\eta\right)q\quad\hbox{on }U,
 \end{equation}
 then $\theta=0$ and $g$ is K\"ahler.

\end{proposition}

\begin{proof}
Equation~\eqref{eq:MG-obstruction} says $\delta(\theta/q)=-F_\cH$. Since $\delta\alpha=-\operatorname{div}(\alpha^\sharp)$, the divergence theorem gives \eqref{eq:MG-flux-domain}. Assume that $U$ is nonempty. Choose $j$ large enough that $\Omega_j=\{q>\varepsilon_j\}$ is nonempty. Along its boundary, $\nu=-(\nabla q)/|\nabla q|$. Thus \eqref{eq:MG-flux-domain} becomes
\begin{equation}\label{eq:MG-level-flux}
 \int_{\Omega_j}F_\cH\,d\mu_g
 =-\int_{\{q=\varepsilon_j\}}
   \frac{A(q)}{\varepsilon_j|\nabla q|}\,d\sigma.
\end{equation}
By \eqref{eq:MG-trace-gap}, the left side is at least $\eta\Vol(\Omega_j)>0$. By \eqref{eq:MG-flux-sign}, the right side is nonpositive. This is a contradiction. Hence $U$ is empty.
\end{proof}

We now assume $n\ge 3$. The surface-case result of Moroianu--Perri \cite[Theorem~1.2(iv)]{MoroianuPerri2026} relies on a Killing field on a covering manifold and on the geometry of a surface of revolution. We first establish the existence of a zero of the Lee form without imposing any condition on the transverse trace. We then use the linearized flow at this zero to control the Lee periods.

\begin{theorem}\label{thm:lee-zero}
Under the assumptions of Theorem~\ref{thm:MG-direction-intro}, if $n\geq3$, the Lee form has a zero.
\end{theorem}

\begin{proof}
Suppose that $q>0$ everywhere. Recall that $\omega(X,Y)=g(JX,Y)$. Put $\eta=q^{-1}J\theta, \Omega=\omega-\theta\wedge\eta, T=d\eta-\frac23\theta\wedge\eta$. We claim that
\begin{equation}\label{eq:lee-contraction}
 \iota_B\Omega=\iota_B T=0.
\end{equation}
The first equality follows from $\iota_B\omega=-\theta$ and $\eta(B)=1$. For the second equality, recall from \cite[(69)--(70)]{MoroianuPerri2026} that $B(q)=0, [B,A]=\frac23qB$. As in the proof of Lemma~\ref{lem:MG-Hessian-bracket}, these imply
\[
 S^\sharp B=JS^\sharp A+\frac23qB,\qquad
 \nabla_BB=JS^\sharp B=-\frac12\operatorname{grad}q-\frac23q A.
\]
Here $(\nabla_BJ)A=0$ by the LCK formula, and $S^\sharp A=\frac12\operatorname{grad}q$. Consequently
\[
 \iota_B dJ\theta=(\nabla_B B)^\flat-\frac12dq
 =-dq-\frac23q\theta,
 \qquad
 \iota_B d\eta=-\frac23\theta.
\]
This proves \eqref{eq:lee-contraction}. Direct differentiation gives
\begin{equation}\label{eq:lee-dTdOmega}
 dT=\frac23\theta\wedge T,\qquad
 d\Omega=\theta\wedge(\Omega+T).
\end{equation}
For $0\le j\le n-1$, define
\begin{equation}\label{eq:lee-Ij}
 I_j=\int_M\theta\wedge\eta\wedge T^j\wedge\Omega^{n-1-j}.
\end{equation}
The top form $T^{j+1}\wedge\Omega^{n-1-j}$ vanishes. Indeed, its contraction with the nowhere vanishing field $B$ is zero by \eqref{eq:lee-contraction}. Expanding the exterior derivative and applying Stokes' theorem gives
\begin{equation}\label{eq:lee-recurrence}
 0=\int_M d\bigl(\eta\wedge T^j\wedge\Omega^{n-1-j}\bigr)
   =\left(\frac{2(j+1)}3+n-1-j\right)I_j
    +(n-1-j)I_{j+1}.
\end{equation}
For $j=n-1$, the last coefficient is zero. Hence $I_{n-1}=0$. Descending in $j$ gives $I_0=0$. But $\Omega^n=0$ for the same contraction reason. Therefore $\omega^n=n\,\theta\wedge\eta\wedge\Omega^{n-1}$. It follows that $I_0>0$. This contradicts $I_0=0$. Hence the Lee form has a zero.
\end{proof}

\begin{theorem}\label{thm:lee-period}
Under the assumptions of Theorem~\ref{thm:MG-direction-intro} with $n\geq3$, let $C$ be a connected component of the zero set of $\theta$, and suppose $\theta\not\equiv0$. Then $C$ is a compact submanifold of even real dimension. If $\dim_{\mathbb R}C=2$ or $\operatorname{codim}_{\mathbb R}C=2$, then the Lee form is exact. In particular, every such metric in complex dimension three is globally conformally K?hler.
\end{theorem}

\begin{proof}
Let $p_0:M_0\to M$ be the connected regular cover corresponding to the kernel of the period homomorphism $\chi([\gamma])=\int_\gamma\theta$. On $M_0$, write $d\varphi=p_0^*\theta$, and suppress pullbacks. The lifted metric is complete. Define
\begin{equation}\label{eq:lee-XYZ}
 r=e^{\varphi/3},\qquad X=rV,\qquad Y=rJV,\qquad
 Z=[X,Y]=\frac13 r^2B.
\end{equation}
The last equality follows from \eqref{eq:MG-special} and $V(r)=JV(r)=0$. We show that $Z$ is Killing. Since $dr=r\theta/3$, \eqref{eq:MG-dvdw} gives $\mathcal L_Xv=\mathcal L_Xw=\mathcal L_Yv=\mathcal L_Yw=0$. Thus $X,Y$ preserve $\mathcal D=\ker v\cap\ker w$. By \eqref{eq:MG-nablaV} and \eqref{eq:MG-nablaJV}, the Lie derivatives $\mathcal L_Xg$ and $\mathcal L_Yg$ vanish on $\mathcal D\times\mathcal D$. Taking commutators of Lie derivatives gives the same statement for $Z$. Moreover,
\[
\nabla_VB=-\frac q6 JV=\nabla_BV,\qquad
\nabla_{JV}B=\frac q6 V=\nabla_BJV.
\]
These equalities follow from the LCK formula for $\nabla J$ and from
\[
\nabla_VA=\frac q3V,\qquad \nabla_{JV}A=\frac q3JV.
\]
Hence $Z$ commutes with $V,JV$. Since $Z$ also preserves $v,w$, the remaining components of $\mathcal L_Zg$ vanish. Since $B(r)=0$, we have
\begin{equation}\label{eq:lee-central}
 [X,Z]=[Y,Z]=0.
\end{equation}
Each constant linear combination of $X,Y,Z$ is complete. Indeed, $r$ is constant along its trajectories, and $|B|$ is bounded by compactness of the base.

Let $\Phi_Z^s$ be the flow of $Z$. Its fixed set for all $s$ is precisely the lifted zero set of $\theta$. At a fixed point $p$, put $L=(\nabla Z)_p$. The differential of the flow at $p$ is $e^{sL}$. In a normal ball, equivariance of the exponential map identifies the fixed set with the exponential image of $\ker L$. Since $L$ is skew-adjoint, its rank is even. Also $L\neq0$. Indeed, an isometry of a connected manifold that fixes a point and has identity differential is the identity. By the commutator identities, $V_p,JV_p\in\ker L$. These local conclusions descend to $M$. Thus $C$ is a closed submanifold of real dimension between $2$ and $2n-2$. Every loop in $C$ has zero Lee period. Hence each component over $C$ maps diffeomorphically to $C$. Fix such a compact lift $C_0$ and a point $p\in C_0$.

We claim that in either dimension specified in the theorem, the flow of $Z$ has a nonzero global period. If $\operatorname{codim}_{\mathbb R}C=2$, then $L$ is a single nonzero rotation block on the normal plane and zero on the tangent space. A period of $e^{sL}$ is a period of the isometry flow. This follows because a point and its differential determine the isometry.

Suppose instead that $\dim_{\mathbb R}C=2$. The fields $X,Y$ on $C_0$ commute, span its tangent bundle, and are complete. Their $\mathbb R^2$-action is transitive, because every orbit is open. The stabilizer of $p$ is a lattice by linear independence and compactness. Choose two independent elements $u,v_0$ in this lattice. Put $D=\det(u,v_0)\neq0$, and set
$U=u_1X+u_2Y,\qquad W=(v_0)_1X+(v_0)_2Y$. Their time-one maps $P,Q$ fix $p$ and commute with $\Phi_Z^s$. Since $[U,W]=DZ$ is central by \eqref{eq:lee-central}, we have $(\Phi_U^s)_*W=W-sDZ$. Hence
\begin{equation}\label{eq:lee-commutator}
 P Q P^{-1} Q^{-1}=\Phi_Z^{-D}.
\end{equation}
Since $P,Q$ commute with $\Phi_Z^s$ and fix $p$, their differentials commute with $L$ on the full complexified tangent space at $p$. In particular, they preserve each eigenspace of $L$. On an eigenspace for $i\mu$ of complex dimension $m_\mu$, the determinant of the commutator is one. Thus $\exp(-iD\mu m_\mu)=1$. Taking a common multiple $b$ of the finitely many multiplicities gives $e^{b|D|L}=I$. Therefore $\Phi_Z^{b|D|}$ fixes $p$ with identity differential. Hence it is the identity on $M_0$.

Finally, the period subgroup of this nonzero Killing field is a nonzero proper closed subgroup of $\mathbb R$. Hence it is a lattice. For each deck transformation $\gamma$, write $\varphi\circ\gamma=\varphi+\chi_\gamma$. Then
\begin{equation}\label{eq:lee-deck}
 \gamma_*Z=e^{-2\chi_\gamma/3}Z.
\end{equation}
Conjugating the flow by $\gamma$ shows that multiplication by $e^{-2\chi_\gamma/3}$ preserves the period lattice in both directions. This positive multiplier must be one. Therefore all Lee periods vanish, and $\theta$ is exact. For $n=3$, the only possible dimensions of $C$ are $2$ and $4$. Theorem~\ref{thm:lee-zero} supplies such a component unless the metric is already K\"ahler. If $\theta=df$ on $M$, then $e^{-f}\omega$ is closed.
\end{proof}

\noindent\textbf{Acknowledgments.}We would like to express our sincere gratitude to Professor Fangyang Zheng for his insightful guidance, valuable discussions, and continued support throughout the course of this research.\\


\begin{thebibliography}{99}
\raggedright

\bibitem{ApostolovDavidovMuskarov1996}
V.~Apostolov, J.~Davidov, and O.~Mu\v{s}karov,
\emph{Compact self-dual Hermitian surfaces},
Trans. Amer. Math. Soc. \textbf{348} (1996), no.~8, 3051--3063.

\bibitem{BalasGauduchon1985}
A.~Balas and P.~Gauduchon,
\emph{Any Hermitian metric of constant non-positive (Hermitian) holomorphic sectional curvature on a compact complex surface is K\"ahler},
Math. Z. \textbf{190} (1985), no.~1, 39--43.

\bibitem{Besse1987}
A.~L. Besse,
\emph{Einstein Manifolds},
Ergebnisse der Mathematik und ihrer Grenzgebiete (3), vol.~10,
Springer-Verlag, Berlin, 1987.

\bibitem{Boothby1958}
W.~M. Boothby,
\emph{Hermitian manifolds with zero curvature},
Michigan Math. J. \textbf{5} (1958), 229--233.

\bibitem{ChenTang2026}
W.~Chen and K.~Tang,
\emph{Constant $k$th-mixed curvature},
Differential Geom. Appl. \textbf{104} (2026), Paper No.~102411, 13 pp.

\bibitem{ChenLi2026}
S.~Chen and J.~Li,
\emph{Compact balanced threefolds and LCK manifolds with constant holomorphic sectional curvature},
\href{https://arxiv.org/abs/2608.05598}{arXiv:2608.05598}, 2026.

\bibitem{ChenZheng2025}
S.~Chen and F.~Zheng,
\emph{On Hermitian manifolds with constant mixed curvature},
Mediterr. J. Math. \textbf{22} (2025), Paper No.~175.
\href{https://arxiv.org/abs/2503.12432v2}{arXiv:2503.12432v2}.

\bibitem{ChenZhengLC2026}
S.~Chen and F.~Zheng,
\emph{Locally conformally K\"ahler manifolds with constant Levi-Civita or Bismut holomorphic sectional curvature},
\href{https://arxiv.org/abs/2608.01893v2}{arXiv:2608.01893v2}, 2026.

\bibitem{ChenZhengThreefold2026}
S.~Chen and F.~Zheng,
\emph{Hermitian threefolds with constant holomorphic sectional curvature},
\href{https://arxiv.org/abs/2609.39282v1}{arXiv:2609.39282v1}, 2026.

\bibitem{ChuLeeTam2022}
J.~Chu, M.-C.~Lee, and L.-F.~Tam,
\emph{K\"ahler manifolds and mixed curvature},
Trans. Amer. Math. Soc. \textbf{375} (2022), no.~11, 7925--7944.
\href{https://arxiv.org/abs/2009.06297v5}{arXiv:2009.06297v5}.

\bibitem{ChuLeeZhu2024}
J.~Chu, M.-C.~Lee, and J.~Zhu,
\emph{On K\"ahler manifolds with non-negative mixed curvature},
J. Reine Angew. Math. \textbf{827} (2025), 313--338.

\bibitem{FreibertSwann2025}
M.~Freibert and A.~Swann,
\emph{Compatibility of balanced and SKT metrics on two-step solvable Lie groups},
Transform. Groups \textbf{30} (2025), no.~1, 235--265.

\bibitem{FusiGentili2026}
E.~Fusi and G.~Gentili,
\emph{A Levi-type decomposition on two-step solvable Lie algebras with a complex structure},
\href{https://arxiv.org/abs/2606.13553v2}{arXiv:2606.13553v2}, 2026.

\bibitem{Gauduchon1977}
P.~Gauduchon,
\emph{Le th\'eor\`eme de l'excentricit\'e nulle},
C. R. Acad. Sci. Paris S\'er. A-B \textbf{285} (1977), A387--A390.

\bibitem{Gauduchon1997}
P.~Gauduchon,
\emph{Hermitian connections and Dirac operators},
Boll. Un. Mat. Ital. B (7) \textbf{11} (1997), no.~2, suppl., 257--288.

\bibitem{GuanGuo2026}
S.~Guan and Y.~Guo,
\emph{Constant Chern holomorphic sectional curvature on two-step solvmanifolds},
preprint, 2026,
\href{https://arxiv.org/abs/2610.34820v1}{arXiv:2610.34820v1}.

\bibitem{GuoZhangMixed}
Y.~Guo and D.~Zhang,
\emph{Lie Hermitian manifolds with constant mixed curvature},
\href{https://arxiv.org/abs/2611.08515}{arXiv:2611.08515}, 2026.

\bibitem{HuangZheng2025}
X.~Huang and F.~Zheng,
\emph{On solvmanifolds with complex commutator and constant holomorphic sectional curvature},
Internat. J. Math. \textbf{36} (2025), no.~6, Paper No.~2550006.
\href{https://arxiv.org/abs/2501.00810v1}{arXiv:2501.00810v1}.

\bibitem{Matsumura2020}
S.~Matsumura,
\emph{On the image of MRC fibrations of projective manifolds with semi-positive holomorphic sectional curvature},
Pure Appl. Math. Q. \textbf{16} (2020), no.~5, 1419--1439.

\bibitem{Matsumura2022}
S.~Matsumura,
\emph{On projective manifolds with semi-positive holomorphic sectional curvature},
Amer. J. Math. \textbf{144} (2022), no.~3, 747--777.

\bibitem{Moroianu2015}
A.~Moroianu,
\emph{Compact lcK manifolds with parallel vector fields},
Complex Manifolds \textbf{2} (2015), 26--33.

\bibitem{MoroianuPerri2026}
A.~Moroianu and G.~Perri,
\emph{Compact lcK manifolds with Gauduchon parallel vector fields},
\href{https://arxiv.org/abs/2610.13657v1}{arXiv:2610.13657v1}, 2026.

\bibitem{Ni2021}
L.~Ni,
\emph{The fundamental group, rational connectedness and the positivity of K\"ahler manifolds},
J. Reine Angew. Math. \textbf{774} (2021), 267--299.

\bibitem{QinTian2026}
X.~Qin and Y.~Tian,
\emph{Chern holomorphic sectional curvature: canonical ampleness, rigidity, and flatness counterexamples},
\href{https://arxiv.org/abs/2609.25762v7}{arXiv:2609.25762v7}, 2026.

\bibitem{Tang2026}
K.~Tang,
\emph{On mixed curvature for Hermitian manifolds},
Pacific J. Math. \textbf{344} (2026), no.~1, 201--218.

\bibitem{TangQuasi2024}
K.~Tang,
\emph{Quasi-positive mixed curvature, vanishing theorems, and rational connectedness},
Bull. Lond. Math. Soc. \textbf{58} (2026), no.~2, Paper No.~e70294.
\href{https://arxiv.org/abs/2405.03895v3}{arXiv:2405.03895v3}.

\bibitem{TangWang2026}
K.~Tang and Z.-C.~Wang,
\emph{Constant $k$th-mixed curvature on locally conformal K\"ahler manifolds},
\href{https://arxiv.org/abs/2609.05852v1}{arXiv:2609.05852v1}, 2026.

\bibitem{TosattiYang2017}
V.~Tosatti and X.~Yang,
\emph{An extension of a theorem of Wu--Yau},
J. Differential Geom. \textbf{107} (2017), no.~3, 573--579.

\bibitem{WuYau2016}
D.~Wu and S.-T.~Yau,
\emph{Negative holomorphic curvature and positive canonical bundle},
Invent. Math. \textbf{204} (2016), no.~2, 595--604.

\bibitem{Yang2018}
X.~Yang,
\emph{RC-positivity, rational connectedness and Yau's conjecture},
Camb. J. Math. \textbf{6} (2018), no.~2, 183--212.

\bibitem{ZhangZhang2023}
S.~Zhang and X.~Zhang,
\emph{On the structure of compact K\"ahler manifolds with nonnegative holomorphic sectional curvature},
\href{https://arxiv.org/abs/2311.18779v4}{arXiv:2311.18779v4}, 2023.

\bibitem{NiLiouville2021}
L.~Ni,
\emph{Liouville theorems and a Schwarz lemma for holomorphic mappings between K\"ahler manifolds},
Comm. Pure Appl. Math. \textbf{74} (2021), no.~5, 1100--1126.

\bibitem{NiZheng2018}
L.~Ni and F.~Zheng,
\emph{Comparison and vanishing theorems for K\"ahler manifolds},
Calc. Var. Partial Differential Equations \textbf{57} (2018), no.~6, article 151, 31 pp.

\bibitem{Yau1982}
S.-T.~Yau,
\emph{Problem section},
in \emph{Seminar on Differential Geometry}, Ann. of Math. Stud., vol.~102,
Princeton Univ. Press, Princeton, NJ, 1982, pp.~669--706.

\bibitem{ZhengSurvey2025}
F.~Zheng,
\emph{Constant holomorphic sectional curvature conjecture and Fino--Vezzoni conjecture},
preprint, \href{https://arxiv.org/abs/2511.20035}{arXiv:2511.20035} (2025).

\end{thebibliography}
\end{document}